\documentclass[11pt,a4paper]{article}
\usepackage[left=25mm,right=25mm,top=24mm,bottom=24mm]{geometry}
\usepackage{amsmath,amssymb,mathtools,amsthm,booktabs,array,needspace,microtype}
\usepackage[hidelinks,unicode,hypertexnames=false,hyperfootnotes=false]{hyperref}
\usepackage{bookmark}
\allowdisplaybreaks[2]

\numberwithin{equation}{section}
\theoremstyle{definition}
\newtheorem{theorem}{Theorem}[section]
\newtheorem{lemma}[theorem]{Lemma}
\newtheorem{corollary}[theorem]{Corollary}
\newtheorem*{remark}{Remark}

\newcommand{\proofstep}[2]{\par\smallskip\Needspace{3\baselineskip}\noindent\textit{Step #1. #2.}\enspace\ignorespaces}
\newcommand{\R}{\mathbb R}
\newcommand{\eone}{e_1}
\newcommand{\etwo}{e_2}
\newcommand{\eps}{\varepsilon}
\newcommand{\dd}{\,\mathrm d}
\newcommand{\Div}{\operatorname{div}}
\newcommand{\curl}{\operatorname{curl}}
\newcommand{\supp}{\operatorname{supp}}
\newcommand{\osc}{\operatorname{osc}}
\newcommand{\essosc}{\operatorname*{ess\,osc}}
\newcommand{\weak}{\rightharpoonup}
\newcommand{\weakstar}{\overset{*}{\rightharpoonup}}
\newcommand{\loc}{\mathrm{loc}}
\newcommand{\ip}[2]{\langle #1,#2\rangle}
\newcommand{\kappaE}{\kappa_0}
\title{An energy criterion for far-field matching of Leray's steady plane flows}
\author{Guo Zhang\textsuperscript{$*$}}
\newcommand{\printauthoraddresses}{%
  \begingroup
  \renewcommand{\thefootnote}{\ensuremath{\ast}}%
  \footnotetext[1]{\raggedright Hubei Key Lab-Math.Sci., Central China Normal University, Wuhan 430079, P. R. China.
  Email: \texttt{guozhang625@hotmail.com}.}%
  \endgroup}
\date{}
\makeatletter
\renewcommand{\@maketitle}{%
  \newpage\null\vskip 8pt
  \begin{center}%
    {\fontsize{20.74}{25}\selectfont\@title\par}%
    \vskip 16pt
    {\large\lineskip .5em
      \begin{tabular}[t]{c}\@author\end{tabular}\par}%
    \ifx\@date\@empty\else\vskip 10pt{\normalsize\@date\par}\fi
  \end{center}%
  \par\vskip 8pt}
\makeatother
\renewenvironment{abstract}{%
  \par\begin{center}\small\bfseries\abstractname\end{center}%
  \begin{list}{}{\setlength{\leftmargin}{24pt}\setlength{\rightmargin}{24pt}%
    \setlength{\topsep}{3pt}\setlength{\parsep}{0pt}}%
  \item\relax\small\linespread{1.08}\selectfont
}{\end{list}\vspace{6pt}}

\hypersetup{pdftitle={An energy criterion for far-field matching of Leray's steady plane flows},pdfauthor={Guo Zhang},pdfkeywords={stationary Navier-Stokes equations, invading domains, Euler flows, energy gap}}
\AtBeginDocument{\synctex=-1\relax}
\begin{document}
\maketitle
\printauthoraddresses
\begin{abstract}
We consider Leray's invading domains construction for steady flow past obstacles in the plane.
The velocity vanishes on the obstacles and equals a fixed vector $b\ne0$ on the expanding outer circle.
We prove that every Leray limit attains $b$ uniformly at infinity if the upper limit of the Dirichlet integrals is less than $8\pi|b|^2$.
The proof combines a blow-down to the unit disk with a blow-up at possible concentration points.
An energy gap for steady Euler flows identifies the disk limit and bounds the mass of a concentration point at intermediate scales.
In rescaled stream-function coordinates the limiting vorticity satisfies a heat equation across the collapsed obstacles.
This yields strong convergence of the gradients on interior annuli.
A weighted estimate for the vorticity then relates the two ends of a long annulus and determines the far-field velocity.
\end{abstract}

\section{Introduction}
Let $\Omega=\R^2\setminus K$ be a connected exterior domain, where $K$ is the union of the pairwise disjoint closures of finitely many bounded simply connected $C^{2,\alpha}$ domains, $0<\alpha<1$.
We consider the steady Navier--Stokes system
\[
 \begin{cases}
 -\Delta W+(W\cdot\nabla)W+\nabla P=0,\quad \Div W=0 &\text{in }\Omega,\\
 W=0 &\text{on }\partial K,\\
 W(z)\longrightarrow b &\text{as }|z|\to\infty ,
 \end{cases}
\]
where $b$ is a nonzero constant vector. After a simultaneous rotation of the coordinates and velocity, we may assume $b=\lambda\eone$, with $\lambda>0$, and $\eone=(1,0)$ .
The system models viscous incompressible flow past cylindrical obstacles with a uniform incident velocity. The existence problem for arbitrary Reynolds numbers was highlighted by Yudovich \cite{Yudovich} as a fundamental question in mathematical hydrodynamics; see also Galdi \cite{GaldiBook}.

In 1933, Leray \cite{Leray} introduced the invading domains method. Let $R_n\to\infty$, $K\Subset B_{R_n}$ and $\Omega_n=B_{R_n}\setminus K$. Consider solutions of
\begin{equation}\label{eq:NSphysical}
 -\Delta W_n+(W_n\cdot\nabla)W_n+\nabla P_n=0,
 \qquad \Div W_n=0\quad\text{in }\Omega_n,
\end{equation}
with
\begin{equation}\label{eq:boundaryphysical}
 W_n|_{\partial K}=0,\qquad W_n|_{\partial B_{R_n}}=b.
\end{equation}
The Dirichlet integrals are bounded independently of $n$. Passing to a subsequence yields a solution $W$ of the exterior equations, with zero boundary value and finite Dirichlet integral, called a \emph{Leray limit}. The central question is whether $W$ also satisfies the prescribed condition at infinity,
\[
 W(z)\longrightarrow b\qquad\text{as }|z|\to\infty.
\]

For small Reynolds numbers, Finn and Smith \cite{FinnSmith} constructed solutions satisfying the prescribed far-field condition by means of estimates for the Oseen system and a contraction argument. For Leray limits, Korobkov and Ren \cite{KRsmall} subsequently established far-field matching in the small Reynolds number regime, using a blow-down analysis, estimates for the Euler pressure and an argument based on the Bernoulli function in the spirit of Amick's work \cite{Amick}. Together with their uniqueness result \cite{KRunique}, this identifies the Leray limits with the Finn--Smith solutions in that regime. Their later viscosity-independent velocity estimates \cite{KRbasic} simplify several of the estimates used in the present work. Other important contributions to the existence theory include \cite{GaldiSym,KPRannals,GuillodWittwer,HillairetWittwer}.

Several questions concerning Leray limits remain open. The work of Gilbarg and Weinberger \cite{GW74,GW} initiated the study of the asymptotic behaviour of plane flows with finite Dirichlet integral ($D$-solutions). Korobkov, Pileckas and Russo proved uniform convergence at infinity for exterior $D$-solutions \cite{KPRfar} and established nontriviality of Leray limits \cite{KPRnon}. These results do not in general ensure that the limiting velocity is nonzero or coincides with $b$. A related rigidity question, going back to the work of Amick \cite{Amick}, is whether a solution of
\[
 \begin{cases}
 -\Delta u+(u\cdot\nabla)u+\nabla p=0,\quad \Div u=0 &\text{in }\Omega,\\
 u|_{\partial K}=0,\qquad \displaystyle\lim_{|z|\to\infty}u(z)=0,\\
 \displaystyle\int_\Omega|\nabla u(z)|^2\dd z<\infty
 \end{cases}
\]
must vanish identically. Far-field matching for arbitrary $\lambda$ in Leray's construction also remains an open problem.

In this paper we establish an energy criterion for far-field matching. Combining the blow-down analysis of Korobkov and Ren with Liouville theorems for steady Euler flows on the disk and on the whole plane, and a local blow-up analysis of energy concentration, we prove the following result. Set
\begin{equation}\label{eq:energies}
 D_n=\int_{\Omega_n}|\nabla W_n(z)|^2\dd z,\qquad
 E_n=\frac{D_n}{\lambda^2},\qquad
 E_\infty=\limsup_{n\to\infty}E_n .
\end{equation}
\begin{theorem}\label{thm:main}
If the sequence \eqref{eq:NSphysical}--\eqref{eq:boundaryphysical} satisfies $E_\infty<8\pi$, then every Leray limit $W$ satisfies
\begin{equation}\label{eq:farfield}
 \lim_{L\to\infty}\ \sup_{\substack{z\in\Omega\\|z|\ge L}}|W(z)-b|=0.
\end{equation}
\end{theorem}
For sufficiently small $\lambda$ and large $n$, Korobkov and Ren \cite[(0.6)]{KRsmall} proved
$D_n\le C\lambda^2/|\log\lambda|$, so that the hypothesis $E_\infty<8\pi$ is satisfied. Our theorem imposes a threshold on the normalized energy of the sequence without a separate smallness assumption on $\lambda$. The condition concerns the approximating sequence, since energy may be lost in taking the Leray limit.

We now describe the main ideas of the proof. Following Korobkov and Ren \cite{KRsmall}, set
\[
 U_n(z)=\lambda^{-1}W_n(R_nz),\qquad p_n(z)=\lambda^{-2}P_n(R_nz).
\]
The viscosity becomes $\nu_n=(\lambda R_n)^{-1}$, and the obstacles shrink to the origin. A subsequential limit $(U_E,p_E)$ satisfies
\[
 \begin{cases}
 (U_E\cdot\nabla)U_E+\nabla p_E=0,\quad \Div U_E=0 &\text{in }B_1,\\
 U_E|_{S_1}=\eone,\qquad
 \displaystyle\int_{B_1}|\nabla U_E(z)|^2\dd z\le E_\infty<8\pi .
 \end{cases}
\]
The disk Liouville theorem (Theorem~\ref{thm:diskgap}) implies $U_E\equiv\eone$. The energy restriction is essential to such a rigidity statement: without it the disk Euler system admits nonconstant solutions with constant trace, as shown in the remark following Theorem~\ref{thm:diskgap}. The key to the Euler energy gap is an integral identity. For $w=V-B$ and $B=\beta\eone$, it reads
\[
 \beta\int_{B_1}(w_1^2+3w_2^2)\dd z=-\int_{B_1}w_1|w|^2\dd z.
\]
A Fourier estimate bounds the cubic term by $\kappa_0\|\nabla w\|_{L^2(B_1)}$ times the quadratic integral, with $\kappa_0<(8\pi)^{-1/2}$; see \cite{Stein,Beckner} for the underlying harmonic analysis. We also establish a corresponding Liouville theorem on the whole plane (Theorem~\ref{thm:planegap}).

By \cite{KPRfar}, the Leray limit $W$ has a uniform limit $a$ at infinity. Suppose that $a\ne b$ and fix a sufficiently small $d>0$. A blow-up at intermediate radii leads to an Euler flow on the whole plane. Control of its far-field velocity and the whole-plane Liouville theorem imply that this flow is constant. Applying the disk and whole-plane results and excluding local concentration, we find a constant vector $c$ with $|c-b|=d$ and radii $s_n\to\infty$ and $T_n\to\infty$, with $s_n/T_n\to0$, such that after passage to a subsequence
\[
 W_n(s_ne_r)\longrightarrow c,\qquad W_n(T_ne_r)\longrightarrow b
 \quad\text{uniformly in }\theta,\qquad e_r=(\cos\theta,\sin\theta).
\]
The choice of radii also ensures $W_{n,1}\ge a_0>0$ on $A(s_n,T_n)$.

The key to comparing the two ends is the identity
\[
 \int_0^{2\pi}\big[W_n(T_ne_r)-W_n(s_ne_r)\big]\dd\theta
 =\int_{A(s_n,T_n)}\frac{\omega_n(z)}{|z|}e_\theta\dd z,
 \qquad e_\theta=(-\sin\theta,\cos\theta),\quad \omega_n=\curl W_n.
\]
Its left-hand side converges to $2\pi(b-c)\ne0$. To prove that the right-hand side tends to zero, we first establish local strong $L^2$ convergence of the gradients at both scales. The main difficulty is that the vorticity may concentrate even where the velocity converges uniformly. In stream-function coordinates with transverse scale $\sqrt{\nu_n}$, the vorticity has a rescaled weak limit governed by a heat equation across the collapsed obstacles. The upstream estimate and local compactness then rule out concentration on fixed interior annuli. For each fixed integer $m\ge2$, the gradient convergence gives
\[
 \int_{A(s_n,2^ms_n)}\frac{|\omega_n(z)|}{|z|}\dd z\longrightarrow0,\qquad
 \int_{A(2^{-m}T_n,T_n)}\frac{|\omega_n(z)|}{|z|}\dd z\longrightarrow0 .
\]
In the intermediate region the positive lower bound on $W_{n,1}$ permits a weighted vorticity estimate. We obtain
\[
 \limsup_{n\to\infty}
 \int_{A(2^ms_n,2^{-m}T_n)}\frac{|\omega_n(z)|}{|z|}\dd z
 \le C2^{-m/4}.
\]
Letting $m\to\infty$ yields the desired contradiction.

Section~\ref{sec:basic} collects the basic velocity and vorticity estimates. Section~\ref{sec:euler} establishes the Euler Liouville theorems. In Section~\ref{sec:disk}, we identify the disk limit, prove locally uniform convergence away from the origin, and establish local strong convergence of the gradients by the heat equation argument. Section~\ref{sec:middle} treats intermediate scales by blow-up analysis and proves the corresponding local strong convergence. For related half-plane rigidity at positive viscosity, see \cite{SunZhang}. Finally, Section~\ref{sec:matching} establishes the weighted vorticity estimate and completes the proof of Theorem~\ref{thm:main}.

\medskip\noindent\textbf{Notation.}
We use $z=(z_1,z_2)$ for a point in the plane and write $\dd z=\dd z_1\dd z_2$. When two coordinate systems are used simultaneously, the change of variables is specified explicitly. Let $\partial_i$ denote differentiation in the current coordinates. Recall the energy notation
\[
 D_n=\int_{\Omega_n}|\nabla W_n(z)|^2\dd z,\qquad E_n=\lambda^{-2}D_n,\qquad
 E_\infty=\limsup_{n\to\infty}E_n .
\]
We also write $D(W)=\int_\Omega|\nabla W(z)|^2\dd z$ and $\mathcal D_\infty=\lambda^2E_\infty$. We set
\[
 B_r(a)=\{z:|z-a|<r\},\quad S_r(a)=\partial B_r(a),\quad
 A_a(r,s)=B_s(a)\setminus\overline{B_r(a)}.
\]
We omit the center if $a=0$. Arc length is denoted by $\dd\sigma$, and $(f)_D=|D|^{-1}\int_D f(z)\dd z$ denotes the average over a bounded domain $D$. We use $(\nabla u)_{ij}=\partial_j u_i$ and
\begin{equation}\label{eq:convention}
 \nabla^\perp f=(\partial_2f,-\partial_1f),\qquad
 \curl u=\partial_1u_2-\partial_2u_1.
\end{equation}
Thus $u=\nabla^\perp\Psi$ implies $\curl u=-\Delta\Psi$ and $\nabla\Psi=(-u_2,u_1)$. Pressures are defined up to additive constants. The letter $C$ denotes a positive constant which may change from line to line.

\Needspace{11\baselineskip}\section{Basic estimates}\label{sec:basic}

\begin{theorem}[Korobkov and Ren {\cite[Corollary~4]{KRbasic}}]\label{thm:KR}
Let $\nu>0$ and let $u$ solve the steady Navier--Stokes equations with viscosity $\nu$
in $B_s(a)$. There is an absolute constant $C_*$, independent of $\nu$, such that
\begin{equation}\label{eq:KRdisk}
 |u(a)-(u)_{B_s(a)}|
 \le C_*\left(\int_{B_s(a)}|\nabla u|^2\dd z\right)^{1/2}.
\end{equation}
\end{theorem}
\noindent Indeed, apply the circle estimate in \cite[(1.8)]{KRbasic} to $u/\nu$ on $B_t(a)$, cancel the common factor $\nu^{-1}$ and average with respect to $2t\,\mathrm dt/s^2$ on $(0,s)$.

\begin{lemma}\label{lem:radial}
Let $0<r_1<r_2$, $u\in H^1(A_a(r_1,r_2);\R^2)$ and $\Div u=0$.
Write $\omega=\curl u$, $e_r(\theta)=(\cos\theta,\sin\theta)$ and $e_\theta(\theta)=(-\sin\theta,\cos\theta)$.
Then
\begin{equation}\label{eq:radialtransfer}
 \int_0^{2\pi}\!\big[u(a+r_2e_r)-u(a+r_1e_r)\big]\dd\theta
 =\int_{A_a(r_1,r_2)}\frac{\omega(z)}{|z-a|}e_\theta\dd z .
\end{equation}
\end{lemma}

\begin{proof}
Set $z=a+re_r(\theta)$ and $\mathcal R(v_1,v_2)=(-v_2,v_1)$. Differentiating the Cartesian components in polar coordinates gives
\[
 \partial_r u-\frac1r\mathcal R\partial_\theta u
 =(\Div u)e_r+(\curl u)e_\theta=\omega e_\theta .
\]
Integration in $\theta$ eliminates the term containing $\partial_\theta u$ by periodicity. Integrating in $r$ from $r_1$ to $r_2$
and using $\dd z=r\dd r\dd\theta$ gives the assertion.
\end{proof}

Our next estimate is motivated by the vorticity flux identity used by Sun and Zhang \cite[Lemma~3.1]{SunZhang} in their analysis of vorticity decay in the half-plane.
If $u\cdot q\ge a_0>0$, the convective part of the vorticity flux $u\omega^2-\nu\nabla(\omega^2)$ controls the enstrophy across sections perpendicular to $q$, while its diffusive part can be estimated by local vorticity dissipation.
Localizing this identity yields the following estimates on arbitrary domains, which will be used at different scales.

\begin{lemma}\label{lem:vorticity}
Let $u$ solve the unforced steady Navier--Stokes equations in an open set $D\subset\R^2$ with viscosity $\nu>0$,
and set $\omega=\curl u$. For any Lipschitz function $\theta$ compactly supported in $D$, define
\[
 \mathcal E_{u,\nu}(\theta)=\int_D
 \big[(u\cdot\nabla(\theta^2))_++4\nu|\nabla\theta|^2\big]\omega^2\dd z.
 \]
For a unit vector $q$, a point $a\in\R^2$ and a bounded interval $I$, set $\Sigma_{a,q}(I)=\{z\in D:(z-a)\cdot q\in I\}$.
Then
\begin{subequations}\label{eq:vorticityestimate}
\begin{equation}\label{eq:basicdiss}
 \nu\int_D\theta^2(z)|\nabla\omega(z)|^2\dd z\le\mathcal E_{u,\nu}(\theta).
\end{equation}
If $u\cdot q\ge a_0>0$ on $\Sigma_{a,q}(I)\cap\supp\theta$, then
\begin{equation}\label{eq:stripflux}
 \int_{\Sigma_{a,q}(I)}\theta^2(z)\omega^2(z)\dd z
 \le C_{a_0}(|I|+\nu)\mathcal E_{u,\nu}(\theta).
\end{equation}
\end{subequations}
\end{lemma}

\begin{proof}
Set $J=u\omega^2-\nu\nabla(\omega^2)$. Since $-\nu\Delta\omega+u\cdot\nabla\omega=0$ and
$\Div u=0$, we have $\Div J=-2\nu|\nabla\omega|^2$. The product rule gives
\[
 \Div(\theta^2J)+2\nu|\nabla(\theta\omega)|^2
 =\big(u\cdot\nabla(\theta^2)+2\nu|\nabla\theta|^2\big)\omega^2 .
\]
Using $\theta^2|\nabla\omega|^2\le 2|\nabla(\theta\omega)|^2+2\omega^2|\nabla\theta|^2$, we obtain
\[
 \Div(\theta^2J)+\nu\theta^2|\nabla\omega|^2
 \le\big[(u\cdot\nabla(\theta^2))_++4\nu|\nabla\theta|^2\big]\omega^2 .
\]
Extend $\theta^2J$ by zero outside $D$. Integration over the plane gives \eqref{eq:basicdiss}.
Integrating instead over the half-plane $\{(z-a)\cdot q<t\}$ gives, for almost every $t$,
\[
 \int_{(z-a)\cdot q=t}\theta^2(z)J(z)\cdot q\dd\sigma(z)
 \le\mathcal E_{u,\nu}(\theta).
\]
On $\Sigma_{a,q}(I)\cap\supp\theta$, Young's inequality yields
\[
 J\cdot q=(u\cdot q)\omega^2-2\nu\omega\,q\cdot\nabla\omega
 \ge\frac{a_0}{2}\omega^2-\frac{2\nu^2}{a_0}|\nabla\omega|^2 .
\]
Integrating the flux estimate in $t\in I$ and applying \eqref{eq:basicdiss}, we obtain
\[
 \frac{a_0}{2}\int_{\Sigma_{a,q}(I)}\theta^2(z)\omega^2(z)\dd z
 \le\left(|I|+\frac{2\nu}{a_0}\right)\mathcal E_{u,\nu}(\theta).
\]
This proves \eqref{eq:stripflux}.

\end{proof}

\begin{remark}
We record three useful consequences of
Lemma~\ref{lem:vorticity}.

Suppose that $B_T(a)\Subset D$, $|u|\le M_0$ in
$B_T(a)$ and $u\cdot q\ge a_0$ on
$\Sigma_{a,q}(I)\cap B_T(a)$.
Taking a standard cutoff supported in $B_T(a)$,
equal to one on $B_{T/2}(a)$, with
$|\nabla\theta|\le C/T$, we obtain from
\eqref{eq:stripflux}
\begin{equation}
\tag{\ref*{eq:vorticityestimate}c}
\label{eq:ballflux}
\begin{aligned}
 &\int_{\Sigma_{a,q}(I)\cap B_{T/2}(a)}
 \omega^2(z)\dd z\\
 &\quad\le C_{a_0}(|I|+\nu)
 \left(\frac{M_0}{T}+\frac{\nu}{T^2}\right)
 \int_{B_T(a)}\omega^2(z)\dd z.
\end{aligned}
\end{equation}

If $\theta=\eta Z$, where $\eta$ and $Z$ are locally
Lipschitz in $D$, $\theta$ is Lipschitz and compactly
supported in $D$, and $u\cdot\nabla Z=0$, then
\[
 u\cdot\nabla(\theta^2)=Z^2u\cdot\nabla(\eta^2),
 \qquad
 |\nabla\theta|^2
 \le 2Z^2|\nabla\eta|^2+2\eta^2|\nabla Z|^2.
\]
Hence, under the positivity assumption of
\eqref{eq:stripflux},
\begin{equation}
\tag{\ref*{eq:vorticityestimate}d}
\label{eq:streamflux}
\begin{aligned}
 &\int_{\Sigma_{a,q}(I)}
 \eta^2(z)Z^2(z)\omega^2(z)\dd z\\
 &\quad\le C_{a_0}(|I|+\nu)\int_D
 \Big[Z^2(u\cdot\nabla(\eta^2))_+
 +\nu Z^2|\nabla\eta|^2
 +\nu\eta^2|\nabla Z|^2\Big]\omega^2(z)\dd z.
\end{aligned}
\end{equation}

Finally, suppose that $D=A_a(r/2,4r)$ and
$|u|\le M$. Taking a standard cutoff supported
in $D$, equal to one on $A_a(r,2r)$, with
$|\nabla\theta|\le C/r$, we obtain from
\eqref{eq:basicdiss} and
$|\omega|^2\le2|\nabla u|^2$
\begin{equation}
\tag{\ref*{eq:vorticityestimate}e}
\label{eq:annulusdiss}
 \int_{A_a(r,2r)}|\nabla\omega(z)|^2\dd z
 \le C\left(\frac1{r^2}+\frac M{\nu r}\right)
 \int_{A_a(r/2,4r)}|\nabla u(z)|^2\dd z.
\end{equation}
\end{remark}

\section{Energy gaps for steady Euler flows}\label{sec:euler}
For $G=B_1$ or $G=\R^2$, consider distributional solutions $(V,\Pi)$ of
\begin{equation}\label{eq:Euler}
 (V\cdot\nabla)V+\nabla\Pi=0,\qquad\Div V=0\quad\text{in }G,
\end{equation}
with $V\in H^1_{\loc}(G;\R^2)$.
\subsection{The unit disk}
For a constant boundary velocity, the pressure regularity used below follows from
\cite[Lemmas~9 and~10]{KRsmall}. We first prove continuity of the velocity and then establish the energy gap.
\begin{theorem}\label{thm:continuity}
Let $(V,\Pi)$ solve \eqref{eq:Euler} in $B_1$, with $V\in H^1(B_1;\R^2)$
and constant trace $V|_{S_1}=B$. Then $V,\Pi \in C(\overline{B_1})$.
\end{theorem}
\begin{proof}

\proofstep{1}{Interior continuity of the speed}
Fix $B_{2r}(a)\Subset B_1$ and put
\[
 A_r=\left(4\pi\int_{B_{2r}(a)}|\nabla V|^2\dd z\right)^{1/2},\quad
 d_r=\sqrt{2\osc_{B_{2r}(a)}\Pi},\quad\delta_r=A_r+d_r.
\]
By slicing in the radial variable we can choose $\rho\in(r,2r)$ such that
$\int_{S_\rho(a)}|\partial_\tau V|\dd\sigma(z)\le A_r$.
Set $D=B_\rho(a)$ and $m=\min_{\partial D}|V|$. Then
$m\le|V|\le m+A_r$ on $\partial D$.
Write $V=\nabla^\perp\Psi$ with $\Psi\in H^2(D)$.
By the Sobolev Morse--Sard theorem and the trace properties of level sets
\cite{BKK,Gui,KPRannals}, for almost every level the regular components are closed curves or arcs ending on the boundary,
and the velocity has a continuous trace along each component. The weak Bernoulli law \cite{Bernoulli,KPRflux} gives
\[
 \bigl||V(z)|-|V(z')|\bigr|^2
 \le\bigl||V(z)|^2-|V(z')|^2\bigr|
 =2|\Pi(z)-\Pi(z')|\le d_r^2
\]
for any two points $z,z'$ of the same component.
An open arc meets the boundary, so $m-\delta_r\le|V|\le m+\delta_r$ on it.
For a closed component $\Gamma$, set $m_\Gamma=\min_\Gamma|V|>0$
and define $F=V/\max\{m_\Gamma,|V|\}$ in its interior.
The boundary map has winding number of absolute value one. The degree formula gives
\[
 \pi=\left|\int_{\mathrm{int}\Gamma}\det\nabla F\dd z\right|
 \le\frac12\int_{\mathrm{int}\Gamma}|\nabla F|^2\dd z
 \le\frac1{2m_\Gamma^2}\int_D|\nabla V|^2\dd z.
\]
Thus $m_\Gamma\le A_r$ and $|V|\le\delta_r$ on each closed component.
The coarea formula transfers these bounds to almost every nonstagnation point. At points where $V=0$ the first bound below is automatic.
Consequently,
\[
 |V|\in[0,\delta_r]\cup[m-\delta_r,m+\delta_r]\quad\text{a.e. in }D.
\]
If $m\le3\delta_r$, the total range has length at most $4\delta_r$.
If $m>3\delta_r$, compose $|V|$ with a smooth function equal to different constants on neighborhoods of the two intervals. By the chain rule the resulting function has zero gradient.
Since $D$ is connected, $|V|$ lies almost everywhere in just one of the intervals.
In either case,
\begin{equation}\label{eq:speedosc}
 \essosc_{B_r(a)}|V|\le4\delta_r.
\end{equation}
By absolute continuity of the energy integral and continuity of the pressure, the right-hand side tends to zero as $r\downarrow0$. Hence the speed has a continuous representative.

\proofstep{2}{Interior continuity of the direction}
Near a nonstagnation point, $0<c\le|V|\le C$.
On a sufficiently small disk an $H^1$ lifting gives $V=|V|(\cos\vartheta,\sin\vartheta)$.
With the convention \eqref{eq:convention} we have
\[
 |V|^2\nabla\vartheta=V_1\nabla V_2-V_2\nabla V_1
 =-\nabla^\perp\Pi,\qquad \Div(|V|^2\nabla\vartheta)=0.
\]
Interior H\"older regularity for uniformly elliptic equations gives continuity of the direction.
At stagnation points continuity of the speed suffices, with the velocity set equal to zero.

\proofstep{3}{Continuity at the boundary}
Fix $a\in S_1$ and extend $V$ by $B$ outside the disk. Choose a circle centered at $a$ as in Step~1. The velocity on its exterior arc equals $B$,
so $|V-B|$ on the interior arc is bounded by $C\|\nabla V\|_{L^2(B_{2r}(a)\cap B_1)}$.
Repeating the level-set argument on the lens $B_\rho(a)\cap B_1$ gives
\[
 |V|\in[0,\eps_r]\cup[|B|-\eps_r,|B|+\eps_r],\qquad\eps_r\to0.
\]
If $B=0$, this suffices. If $B\ne0$, connectedness and the trace on the unit circle exclude the first interval for small $r$.
Thus $|V|\to|B|$.
Subtract the constant boundary angle from the local lifting. Boundary H\"older regularity for the angle equation with zero Dirichlet data shows that the direction tends to $B/|B|$.
Hence $V\to B$, as claimed.
\end{proof}
\begin{theorem}\label{thm:diskgap}
Let $(V,\Pi)$ solve \eqref{eq:Euler} in $B_1$, with $V\in H^1(B_1;\R^2)$ and nonzero constant trace $V|_{S_1}=B$.
If $V\not\equiv B$, then
\begin{equation}\label{eq:diskgap}
 \int_{B_1}|\nabla V|^2\dd z\ge8\pi|B|^2.
\end{equation}
\end{theorem}
\begin{proof}
\proofstep{1}{An integral identity}
Rotate coordinates and velocity simultaneously so that $B=\beta\eone$, where $\beta=|B|$.
Put $w=V-B$. Since $w\in H_0^1(B_1)$ is divergence free, there is a stream function
$\psi\in H_0^2(B_1)$ such that $w=\nabla^\perp\psi$. Set
\[
 A=\nabla^\perp(z_1\psi)=z_1w-\psi\etwo\in H_0^1(B_1;\R^2).
\]
and use $A$ as a test field in \eqref{eq:Euler}.
Since $V\cdot\nabla\psi=-\beta w_2$, integration by parts gives
\begin{align*}
 \int_{B_1} z_1(V\cdot\nabla w)\cdot w\dd z
     &=-\frac12\int_{B_1}(\beta+w_1)|w|^2\dd z,\\
 -\int_{B_1}\psi(V\cdot\nabla w_2)\dd z
     &=\int_{B_1} w_2V\cdot\nabla\psi\dd z=-\beta\int_{B_1} w_2^2\dd z.
\end{align*}
All boundary terms vanish because $w=\psi=0$ on the boundary. Hence
\begin{equation}\label{eq:Euleridentity}
 \beta\int_{B_1}(w_1^2+3w_2^2)\dd z=-\int_{B_1}w_1|w|^2\dd z.
\end{equation}
Extend $w$ by zero to the plane. The extension still belongs to $H^1$ and is divergence free.

\proofstep{2}{The cubic estimate}
Write $M=M(w)=\int_{\R^2}(w_1^2+3w_2^2)\dd z$ and
$E=E(w)=\int_{\R^2}|\nabla w|^2\dd z$. We claim that
\begin{equation}\label{eq:cubic}
 \left|\int_{\R^2}w_1|w|^2\dd z\right|
 \le\kappaE M(w)\sqrt{E(w)},\qquad
 \kappaE^2=\frac{45-8\sqrt3}{256\pi}<\frac1{8\pi}.
\end{equation}
We use the unitary Fourier transform (see, e.g., \cite{Stein})
$\widehat w(\xi)=(2\pi)^{-1}\int_{\R^2}e^{-iz\cdot\xi}w(z)\dd z$.
Since $\Div w=0$, we have $\xi\cdot\widehat w=0$ and consequently $ M(w)=\int_{\R^2}\frac{\xi_2^2+3\xi_1^2}{|\xi|^2}|\widehat w|^2\dd\xi$. Put
\[
 g_\pm=w_1\pm\frac{w_2}{\sqrt3},\qquad
 a_\pm(\xi)=\frac{(\xi_2\mp\xi_1/\sqrt3)^2}{|\xi|^2}.
\]
Then $(g_+^3+g_-^3)/2=w_1|w|^2$,
$|\widehat g_\pm|^2=a_\pm|\widehat w|^2$ and $\frac{\xi_2^2+\xi_1^2/3}{|\xi|^2}=\frac{a_{+}+a_{-}}{2}$.
The sharp Hausdorff--Young inequality \cite{Beckner} gives
\begin{equation}\label{eq:HY}
 \|g_\pm\|_3^3\le\frac3{8\pi}\|\widehat g_\pm\|_{3/2}^3.
\end{equation}
For any positive weight $\mathcal K$, H\"older's inequality yields
\begin{equation}\label{eq:weightedFourier}
 \|\widehat g_\pm\|_{3/2}^3
 \le\left(\int_{\R^2} \mathcal K|\widehat w|^2\dd\xi\right)^{3/2}
       \left(\int_{\R^2}\frac{a_\pm^3}{\mathcal K^3}\dd\xi\right)^{1/2}.
\end{equation}
To recover $M$ by averaging over the two signs, set
\[
 \gamma (\xi)=\frac{\xi_2^2+3\xi_1^2}{\xi_2^2+\xi_1^2/3},\qquad
 \mathcal K_\pm=|\xi|^2+T\gamma a_\pm,\qquad
 M_\pm=\int_{\R^2} \gamma a_\pm|\widehat w|^2\dd\xi.
\]
where $T>0$ will be chosen below.
By Plancherel's identity,
\begin{equation}\label{eq:Mpm}
 \frac{M_++M_-}{2}=M,\qquad
 \int_{\R^2} \mathcal K_\pm|\widehat w|^2\dd\xi=E+TM_\pm.
\end{equation}
In polar coordinates, integration first in the radial variable gives
\[
 \int_{\R^2}\frac{a_\pm^3}{\mathcal K_\pm^3}\dd\xi
   =\frac1{4T^2}\int_{S_1}\frac{a_\pm}{\gamma ^2}\dd\sigma(\xi)
   =\frac{\pi I_0}{2T^2},
\]
where
\begin{align*}
 I_0&=\frac1\pi\int_\R
       \frac{(t^2+1/3)^3}{(1+t^2)^2(t^2+3)^2}\dd t
     =\frac{90-16\sqrt3}{243}.
\end{align*}

Substitution into \eqref{eq:HY}--\eqref{eq:weightedFourier} yields
\[
 \|g_\pm\|_3^3\le\frac3{8\pi}\sqrt{\frac{\pi I_0}{2}}
                    \frac{(E+TM_\pm)^{3/2}}{T}.
\]
For $w\ne0$ we have $M_\pm>0$. Choosing $T=2E/M_\pm$ gives
\[
 \|g_\pm\|_3^3\le\sqrt{\frac{243I_0}{512\pi}}\,M_\pm\sqrt E.
\]
Averaging over the signs and using \eqref{eq:Mpm} proves \eqref{eq:cubic}.
The case $w=0$ is immediate.
This argument applies to every real divergence-free field $w\in H^1(\R^2;\R^2)$.
\proofstep{3}{The energy gap}
Returning to the disk, suppose that $V\not\equiv B$. Then $M(w)>0$.
Combining \eqref{eq:Euleridentity} with \eqref{eq:cubic} and cancelling $M(w)$, we obtain
\[
 \int_{B_1}|\nabla V|^2\dd z\ge\kappaE^{-2}|B|^2\geq8\pi|B|^2.
\]
This proves the asserted gap.
\end{proof}
\begin{remark}
The trace alone does not imply rigidity. To see this, let $J_j$ denote the Bessel function of the first kind of order $j$, let $k>0$ be a zero of $J_2$, and use polar coordinates $(r,\theta)$ in $B_1$. Set
\[
 \Psi(r,\theta)=\frac{J_1(kr)}{J_1(k)}\sin\theta,\qquad
 V=(\partial_2\Psi,-\partial_1\Psi),\qquad
 \Pi=-\tfrac12\bigl(|V|^2+k^2\Psi^2\bigr).
\]
Indeed, $kJ_1'(k)=J_1(k)-kJ_2(k)=J_1(k)$, so $J_1(k)\ne0$ by uniqueness for Bessel's equation. The series for $J_1$ gives smoothness at the origin. On $r=1$ we have $\partial_r\Psi=\sin\theta$ and $r^{-1}\partial_\theta\Psi=\cos\theta$, whence $V=\eone$. Moreover,
\[
 -\Delta\Psi=k^2\Psi,\qquad
 (V\cdot\nabla)V=\nabla(|V|^2/2)+k^2\Psi\nabla\Psi=-\nabla\Pi .
\]
Thus $V$ is a smooth, nonconstant Euler flow of finite Dirichlet integral. This example shows that constant boundary velocity alone does not imply rigidity for the disk Euler problem. It does not establish optimality of the energy threshold or show that such a flow can arise as a Leray blow-down.
\end{remark}

\subsection{The whole plane}
The interior argument of Theorem~\ref{thm:continuity} gives the following result. Indeed, the pressure is locally continuous by the Jacobian estimate of Wente \cite{Wente} applied to $\Delta\Pi=2\det\nabla V$, up to a harmonic summand.
\begin{theorem}\label{thm:planecontinuity}
Let $(V,\Pi)$ be a distributional solution of \eqref{eq:Euler} in the plane with $V\in H^1_{\loc}(\R^2;\R^2)$.
Then $V,\Pi \in C(\R^2)$.
\end{theorem}

\begin{theorem}\label{thm:planegap}
Let $(V,\Pi)$ solve \eqref{eq:Euler} in $\R^2$, with $V\in H^1_{\loc}(\R^2;\R^2)$
and $\int_{\R^2}|\nabla V|^2\dd z<\infty$. Assume that $V(z)$ tends as $|z|\to\infty$ to a nonzero constant vector $B$.
If $V\not\equiv B$, then
\[
 \int_{\R^2}|\nabla V|^2\dd z\ge8\pi|B|^2.
\]
\end{theorem}
\begin{proof}
\proofstep{1}{Compact support of the vorticity}
 Rotate so that $B=\beta\eone$ with $\beta=|B|>0$, and set $q_\pm=(\eone\pm\etwo)/\sqrt2$.
By the far-field condition there exists $L$ such that $V\cdot q_\pm\ge\beta/(2\sqrt2)$ for $|z|>L$.
Choose $\chi_R\in C_c^\infty(B_{2R})$ with $0\le\chi_R\le1$, equal to one on $B_R$,
and satisfying $|D^j\chi_R|\le C_jR^{-j}$ for $j=1,2$. For $q=q_+$ or $q_-$,
testing with $(z\cdot q-L)_+\chi_R$ in $\Div(V\omega^2)=0$ yields
\[
 \int_{z\cdot q>L}(V\cdot q)\omega^2\chi_R\dd z
 =-\int_{\R^2}(z\cdot q-L)_+\omega^2V\cdot\nabla\chi_R\dd z.
\]
The right-hand side is bounded in absolute value by $C\|V\|_\infty\int_{|z|>R}\omega^2\dd z$, which tends to zero.
Testing with $-(-z\cdot q-L)_+\chi_R$ treats the opposite half-plane.
Thus $\omega$ is supported in the compact intersection of the strips $|z\cdot q_\pm|\le L$.

\proofstep{2}{Square integrability of the perturbation}
Let $K_{\mathrm{BS}}(z)=(-z_2,z_1)/(2\pi|z|^2)$.
The Biot--Savart law gives
$V=B+K_{\mathrm{BS}}*\omega$. Indeed, the difference of the two sides is divergence free and curl free, with gradient in $L^2$. It is therefore constant,
and its limit at infinity is zero.
Testing $\Div(V\omega)=0$ against a cutoff of $z_1$ that agrees with it near the support of the vorticity gives
\begin{align*}
 0&=\int_{\R^2}V_1\omega\dd z\\
  &=\beta\int_{\R^2}\omega\dd z+
  \int_{\R^2}\int_{\R^2} K_{\mathrm{BS},1}(z-z')\omega(z')\omega(z)\dd z'\dd z
  =\beta\int_{\R^2}\omega\dd z .
\end{align*}
The double integral converges absolutely since $\omega$ has compact support and belongs to $L^2$, while the kernel is locally in $L^1$.
Interchanging $z$ and $z'$ and using oddness of the kernel shows that this integral vanishes. Thus $\int_{\R^2}\omega\dd z=0$.
If $\supp\omega\subset B_{R_0}$, then for $|z|>2R_0$,
\[
 |V(z)-B|\le\int_{\R^2}|K_{\mathrm{BS}}(z-z')-K_{\mathrm{BS}}(z)|\,|\omega(z')|\dd z'
 \le\frac C{|z|^2}\int_{\R^2}|z'|\,|\omega(z')|\dd z'.
\]
In particular, $w=V-B\in H^1\cap L^\infty$.

\proofstep{3}{The global integral identity}
Write $w=\nabla^\perp\psi$ and use the cutoff $\chi_R$ from Step~1. Set
\[
 c_R=(\psi)_{A(R,2R)},\qquad h_R=z_1\chi_R.
\]
Testing with $\nabla^\perp[h_R(\psi-c_R)]$ and integrating by parts gives
\begin{align*}
0={}&-\frac12\int_{\R^2}(V\cdot\nabla h_R)|w|^2\dd z
 -\int_{\R^2}(V\cdot\nabla\psi)w\cdot\nabla^\perp h_R\dd z\\
 &-\int_{\R^2}(\psi-c_R)w\cdot(V\cdot\nabla)\nabla^\perp h_R\dd z.
\end{align*}
The last integrand is supported in $A(R,2R)$. By $|D^2h_R|\le C/R$ and the Poincar\'e inequality on the annulus,
the absolute value of this term is bounded by
\[
 C\|V\|_\infty\|w\|_{L^2(A(R,2R))}^2\longrightarrow0.
\]
In the first two terms use $V\cdot\nabla\psi=-\beta w_2$, $\nabla h_R\to\eone$ and dominated convergence
to obtain
\begin{equation}\label{eq:planeidentity}
 \beta\int_{\R^2}(w_1^2+3w_2^2)\dd z=-\int_{\R^2}w_1|w|^2\dd z.
\end{equation}
This last argument requires only a global $H^1\cap L^\infty$ perturbation, with no additional pointwise condition at infinity.
Combining this identity with \eqref{eq:cubic} gives $\int_{\R^2}|\nabla V|^2\dd z\ge\kappaE^{-2}|B|^2>8\pi|B|^2$.
\end{proof}

\section{The rescaled Leray sequence on the unit disk}\label{sec:disk}
In physical coordinates the circle carrying the prescribed velocity $b$ recedes to infinity as $n$ increases. To retain this boundary condition,
we first blow down by the scaling $U_n(z)=\lambda^{-1}W_n(R_nz)$, fixing the outer circle at $S_1$.
The viscosity then tends to zero and the obstacles shrink to the origin. After identifying the Euler limit on the disk,
we estimate the perturbation and show that $U_n$ converges locally uniformly in the punctured disk to $\eone$.
We then study the limiting enstrophy measure to prove strong convergence of $\nabla U_n$ to zero on each fixed interior annulus.

\subsection{Blow-down and the Euler limit on the disk}\label{sub:diskEuler}
Let $(W_n,P_n)$ satisfy \eqref{eq:NSphysical} and \eqref{eq:boundaryphysical}. Set
\[
 \delta_n=R_n^{-1},\qquad \nu_n=(\lambda R_n)^{-1},\qquad
 K_n=\delta_n K,\qquad \mathcal G_n=B_1\setminus K_n.
\]
Dividing the velocity by $\lambda$ and the pressure by $\lambda^2$, we write
\[
 U_n(z)=\lambda^{-1}W_n(R_nz),\qquad p_n(z)=\lambda^{-2}P_n(R_nz).
\]
Then $\delta_n=\lambda\nu_n$ and, in $\mathcal G_n$,
\begin{equation}\label{eq:NSscaled}
 -\nu_n\Delta U_n+(U_n\cdot\nabla)U_n+\nabla p_n=0,
 \qquad \Div U_n=0.
\end{equation}
By \eqref{eq:boundaryphysical}, $U_n$ vanishes on the inner boundary and equals $\eone$ on $S_1$.
Extend $U_n$ by zero in $K_n$. Set $q_n=U_n-\eone$ in the disk and extend $q_n$ by zero outside $B_1$. By \cite[Theorem~9, (1.20)]{KRbasic},

\begin{equation}\label{eq:qbounds}
 q_n|_{B_1}\in H_0^1(B_1),\quad
 \|q_n\|_{L^\infty(\R^2)}\le C,\quad
 \int_{\R^2}|\nabla q_n(z)|^2\dd z
 =\frac1{\lambda^2}\int_{\Omega_n}|\nabla W_n(y)|^2\dd y=E_n.
\end{equation}
Set $\omega_n=\curl q_n$, so that in $B_1$ we have $\omega_n=\curl U_n$.

Suppose that $E_\infty<\infty$. By the disk compactness argument of Korobkov and Ren
\cite[Section~4, (4.3)--(4.8)]{KRsmall}, after a suitable normalization of the pressures,
every subsequence has a further subsequence such that
\[
 \begin{aligned}
 U_n&\weak U_E &&\text{in }H^1(B_1),\\
 p_n&\weak p_E &&\text{in }H^1(A(\delta,1-\delta))\quad(0<\delta<1/2).
 \end{aligned}
\]
Here $U_E\in H^1(B_1)$, $p_E\in H^1_{\loc}(B_1)$ and
\[
 \begin{cases}
 (U_E\cdot\nabla)U_E+\nabla p_E=0,\quad \Div U_E=0 &\text{in }B_1,\\
 U_E=\eone &\text{on }S_1.
 \end{cases}
\]
By \eqref{eq:qbounds} and weak lower semicontinuity,
\[
 \int_{B_1}|\nabla U_E(z)|^2\dd z\le E_\infty .
\]
If $E_\infty<8\pi$, Theorem~\ref{thm:diskgap} gives $U_E\equiv\eone$.
Uniqueness of this limit and compact embedding yield the following conclusion.

\begin{theorem}[Euler limit on the disk]\label{thm:diskEuler}
If $E_\infty<8\pi$, the entire sequence satisfies
\begin{equation}\label{eq:diskconvergence}
 U_n\weak\eone\text{ in }H^1(B_1),\qquad
 U_n\to\eone\text{ in }L^p(B_1)\quad(1\le p<\infty).
\end{equation}
\end{theorem}

\subsection{Locally uniform convergence of the velocities}\label{sub:diskvel}
By Theorem~\ref{thm:diskEuler}, $q_n\to0$ in $L^2(B_1)$.
To obtain uniform convergence we first relate $\|q_n\|_2$ to $\nu_n$ using the test field from the proof of the disk energy gap.
Here the field must also vanish on the boundary of the shrinking obstacle.
Choose $\psi_n\in H_0^2(B_1)$ such that $q_n=\nabla^\perp\psi_n$.
Fix $C_K>0$ with $K\Subset B_{C_K}$. Take $\eta\in C_c^\infty(B_{2C_K})$ equal to one on $B_{C_K}$ and write
$\eta_n(z)=\eta(z/\delta_n)$.

\begin{lemma}\label{lem:rate}
Suppose that $E_\infty<8\pi$. Then the perturbation $q_n=U_n-\eone=(q_{n,1},q_{n,2})$ satisfies
\begin{equation}\label{eq:L2rate}
 \limsup_{n\to\infty}\frac{\|q_n\|_{L^2(B_1)}^2}{\nu_n}
\le\frac{2E_\infty}{1-\sqrt{E_\infty/(8\pi)}} .
\end{equation}
\end{lemma}

\begin{proof}
By \eqref{eq:qbounds}, \eqref{eq:diskconvergence} and the Poincar\'e inequality, $\psi_n\to0$ in $H^1(B_1)$, while
$\|\psi_n\|_{H^2}\le C$. Compact embedding gives $\|\psi_n\|_\infty\to0$.
Put
\[
 A_n=\nabla^\perp(z_1\psi_n)=z_1q_n-\psi_n\etwo,\ \ \ \ \ \ \ G_n=\nabla^\perp\!\left[\eta_n z_1\psi_n\right].
\]

Then $A_n-G_n$ is an admissible divergence-free test field
with zero trace in the fluid domain. Testing \eqref{eq:NSscaled}
with $A_n-G_n$ and integrating by parts, we obtain
\begin{align*}
 &\nu_n\int_{B_1}\nabla q_n:\nabla A_n\dd z
 +\int_{B_1}(U_n\cdot\nabla)q_n\cdot A_n\dd z\\
 &=\nu_n\int_{B_1}\nabla q_n:\nabla G_n\dd z
 +\int_{B_1}(U_n\cdot\nabla)q_n\cdot G_n\dd z.
\end{align*}

On the support of the correction, $|z|\le C\delta_n$ and $\|\nabla\psi_n\|_\infty=\|q_n\|_\infty\le C$.
Differentiation gives
\[
 \|G_n\|_2\le C\delta_n(\|\psi_n\|_\infty+\delta_n),\qquad
 \|\nabla G_n\|_2\le C(\|\psi_n\|_\infty+\delta_n).
\]
Since $\delta_n=\lambda\nu_n$, the viscous and convective errors due to $G_n$ are bounded respectively by
$C\nu_n\|\nabla G_n\|_2$ and $C\|G_n\|_2$, both $o(\nu_n)$.

For the viscous term involving $A_n$, use $\Div q_n=0$ and the zero outer trace to obtain
\begin{equation}\label{eq:viscousidentity}
 \int_{B_1}\nabla q_n:\nabla(z_1q_n-\psi_n\etwo)\dd z
   =\int_{B_1}z_1|\nabla q_n|^2\dd z.
\end{equation}

The convective term is computed as in Step~1 of the proof of Theorem~\ref{thm:diskgap}. Thus
\begin{equation}\label{eq:finiteidentity}
 \frac12M(q_n)+\frac12\int_{B_1}q_{n,1}|q_n|^2\dd z
   =\nu_n\int_{B_1}z_1|\nabla q_n|^2\dd z+o(\nu_n).
\end{equation}
where $M(q_n)=\int_{B_1}\big(q_{n,1}^2(z)+3q_{n,2}^2(z)\big)\dd z .$

Applying \eqref{eq:cubic} to the zero extension of $q_n$ gives
\[
 \left|\int_{B_1} q_{n,1}|q_n|^2\dd z\right|
 \le\sqrt{E_n/(8\pi)}\,M(q_n).
\]
Since $|z_1|\le1$ and $\|q_n\|_2^2\le M(q_n)$, we obtain
\[
 \left(1-\sqrt{E_n/(8\pi)}\right)M(q_n)
 \le2\nu_n E_n+o(\nu_n).
\]
As $E_\infty<8\pi$, the coefficient on the left is eventually bounded away from zero. Dividing by $\nu_n(1-\sqrt{E_n/(8\pi)})$ and taking the upper limit proves \eqref{eq:L2rate}.

\end{proof}

\begin{theorem}\label{thm:uniformdisk}
Suppose that $E_\infty<8\pi$. For $0<r<R<1$ let $K_0=\overline{A(r,R)}$. Then for all sufficiently large $n$,
\begin{equation}\label{eq:uniforminterior}
 \sup_{z\in K_0}|U_n(z)-\eone|\le C_{K_0}\nu_n^{1/8}.
\end{equation}
In particular, $U_n$ converges locally uniformly in $B_1\setminus\{0\}$ to $\eone$.
\end{theorem}
\begin{proof}
Choose an open neighborhood of $K_0$, say $D\Subset B_1\setminus\{0\}$, and take $\theta\in C_c^\infty(B_1\setminus\{0\})$ equal to one on $D$.
For large $n$, $\supp\theta$ avoids the obstacle. By \eqref{eq:qbounds} and \eqref{eq:basicdiss},
\begin{equation}\label{eq:localdiss}
 \int_D\big(\omega_n^2(z)+\nu_n|\nabla\omega_n(z)|^2\big)\dd z\le C_D.
\end{equation}
Fix $a>0$ so that for every $z\in K_0$ we have $\overline{B_{2a}(z)}\subset D$.
For each such $z$ we can choose, by radial integration, $\rho\in(a,2a)$ such that
\[
 \int_{S_\rho(z)}\big(\omega_n^2(y)+\nu_n|\partial_\tau\omega_n(y)|^2\big)\dd\sigma(y)\le C .
\]
One-dimensional interpolation on the circle gives
\[
 \|\omega_n\|_{L^\infty(S_\rho(z))}^2
 \le C\|\omega_n\|_{L^2(S_\rho(z))}
       \big(\|\omega_n\|_{L^2(S_\rho(z))}+\|\partial_\tau\omega_n\|_{L^2(S_\rho(z))}\big)
 \le C\nu_n^{-1/2}.
\]
Applying the maximum principle to $-\nu_n\Delta\omega_n+U_n\cdot\nabla\omega_n=0$ yields
$\|\omega_n\|_{L^\infty(B_a(z))}\le C\nu_n^{-1/4}$.

For $0<\ell<a$ set $v_{n,z}=K_{\mathrm{BS}}*(\mathbf1_{B_\ell(z)}\omega_n)$, where
$K_{\mathrm{BS}}$ is the Biot--Savart kernel from the proof of Theorem~\ref{thm:planegap}. Since
$\int_{B_{2\ell}}|K_{\mathrm{BS}}(y)|\dd y\le C\ell$,
we have $\|v_{n,z}\|_{L^\infty(B_\ell(z))}\le C\ell\nu_n^{-1/4}$.
In $B_\ell(z)$, $q_n-v_{n,z}$ is divergence free and curl free, hence componentwise harmonic. The mean value formula and Lemma~\ref{lem:rate} give
\begin{align*}
 |q_n(z)|&\le \frac{1}{\pi\ell^2}\int_{B_\ell(z)}|q_n(y)|\dd y
             +2\|v_{n,z}\|_{L^\infty(B_\ell(z))}\\
 &\le C\ell^{-1}\nu_n^{1/2}+C\ell\nu_n^{-1/4}.
\end{align*}
Taking $\ell=\nu_n^{3/8}$ proves \eqref{eq:uniforminterior}.
\end{proof}

\subsection{Strong convergence of the gradients and localization of concentration}\label{sub:outer}
Theorem~\ref{thm:uniformdisk} controls the velocity perturbation but does not by itself preclude concentration of the Dirichlet integral on a fixed interior annulus.
We now rule out this possibility.

\begin{theorem}\label{thm:strong}
Suppose that $E_\infty<8\pi$. Then for every $0<r<R<1$,
\begin{equation}\label{eq:strongdisk}
 \lim_{n\to\infty}\int_{A(r,R)}|\nabla U_n(z)|^2\dd z=0 .
\end{equation}
\end{theorem}

The proof has three parts. A weighted identity and the vorticity equation first confine any interior concentration to the downstream ray.
In stream-function coordinates along this ray, the weak limit of the rescaled vorticity solves the heat equation and vanishes upstream. It must therefore vanish everywhere.
Finally, local compactness and a bound outside a thin stream tube complete the \hyperlink{disk-strong-proof.3}{proof of Theorem~\ref*{thm:strong}} in Section~\ref{sub:compact}.

By Theorem~\ref{thm:uniformdisk} and \eqref{eq:qbounds},
\begin{equation}\label{eq:commonbound}
 U_n\to\eone\ \text{locally uniformly in }B_1\setminus\{0\},\qquad
 \|U_n\|_{L^\infty(B_1)}+\|\nabla U_n\|_{L^2(B_1)}+\|\omega_n\|_{L^2(B_1)}\le C .
\end{equation}
From any subsequence we may extract a further subsequence such that
\begin{equation}\label{eq:commonmeasure}
 |\nabla q_n|^2\dd z\weakstar\mu,\qquad
 \omega_n^2\dd z\weakstar\mu\qquad\text{in }\R^2,\qquad
 \supp\mu\subset\overline{B_1}.
\end{equation}
The two measures have the same limit. Indeed, $\Div q_n=0$ and
\begin{equation}\label{eq:detidentity}
 \omega_n^2-|\nabla q_n|^2
 =2\det\nabla q_n
 =2\partial_1(q_{n,1}\partial_2q_{n,2})-2\partial_2(q_{n,1}\partial_1q_{n,2}).
\end{equation}
Since $\|q_n\|_2\to0$ and $\|\nabla q_n\|_2\le C$, the right-hand side tends to zero in distributions.

To exclude concentration upstream we replace the linear weight in Lemma~\ref{lem:rate}, namely $z_1$, by a smooth approximation to $\min\{z_1,0\}$.
We first show that the cubic term in the resulting identity tends to zero even after division by $\nu_n$.

\begin{lemma}\label{lem:critical}
Suppose that $E_\infty<8\pi$. Then
\begin{equation}\label{eq:criticalvanish}
 \nu_n^{-1}\int_{B_1}|q_n(z)|^3\dd z\to0.
\end{equation}
\end{lemma}

\begin{proof}
Arguing by contradiction, set $\eps_n=\sqrt{\nu_n}$, blow up by $z=\eps_n y$ and put $f_n(y)=q_n(\eps_n y)$.
By \eqref{eq:qbounds} and \eqref{eq:L2rate},
\[
 \|f_n\|_2^2=\nu_n^{-1}\|q_n\|_2^2\le C,\qquad
 \|\nabla f_n\|_2^2=E_n,\qquad \|f_n\|_\infty\le C .
\]
After extraction,
\[
 \int_{\R^2}|f_n(y)|^3\dd y
 =\nu_n^{-1}\int_{B_1}|q_n(z)|^3\dd z\ge c>0 .
\]
On each unit square $Q_j=j+(0,1)^2$ we apply H\"older's inequality and $H^1(Q_j)\hookrightarrow L^4(Q_j)$. Summing gives
\[
 c\le\sum_{j\in\mathbb Z^2}\|f_n\|_{L^2(Q_j)}\|f_n\|_{L^4(Q_j)}^2
 \le C\|f_n\|_{H^1(\R^2)}^2\sup_{j\in\mathbb Z^2}\|f_n\|_{L^2(Q_j)} .
\]
Thus there exist $j_n\in\mathbb Z^2$ such that $g_n(y)=f_n(j_n+y)=q_n(\eps_n(j_n+y))$ satisfies $\|g_n\|_{L^2(Q_0)}\ge c_0>0$.
Passing to a further subsequence, we have
\[
 g_n\weak w\quad\text{in }H^1(\R^2),\qquad
 g_n\to w\quad\text{in }L^2_{\loc}(\R^2).
\]
Set $V=\eone+w$. By these convergences and the uniform bound,
\begin{equation}\label{eq:profilebounds}
 \|w\|_{L^2(Q_0)}\ge c_0,\qquad
 \|w\|_\infty\le C,\qquad \Div w=0,\qquad
 \int_{\R^2}|\nabla w(y)|^2\dd y\le E_\infty<8\pi .
\end{equation}
After dilation and translation, $\eone+g_n$ solves the Navier--Stokes equations with viscosity $\eps_n$ in
\[
 \mathcal H_n=B_{\eps_n^{-1}}(-j_n)\setminus(\lambda\eps_n K-j_n).
\]
Since the outer disk meets $Q_0$, $d_n=\eps_n^{-1}-|j_n|\ge-\sqrt2$.
After extraction there are two cases, according to the limit of $d_n$.

\par\smallskip\noindent\textit{Case 1: $d_n\to+\infty$.}
Passing to the limit against compactly supported solenoidal tests gives the Euler equations away from a possible limit point of the shrinking obstacle. This point is removable: the functional $\zeta\mapsto\int_{\R^2}(V\cdot\nabla)V\cdot\nabla^\perp\zeta\dd y$ is continuous in $H^1$, and a point has zero $H^1$ capacity. Recovering the pressure gives
\[
 \begin{cases}
 (V\cdot\nabla)V+\nabla\Pi=0,\quad \Div V=0 &\text{in }\R^2,\\
 \displaystyle\int_{\R^2}|\nabla V(y)|^2\dd y<8\pi .
 \end{cases}
\]
Since $w\in H^1(\R^2)\cap L^\infty(\R^2)$, Step~3 of the proof of Theorem~\ref{thm:planegap} yields $V\equiv\eone$ in $\R^2$. Thus $w\equiv0$ in $\R^2$, contradicting $\|w\|_{L^2(Q_0)}\ge c_0$.

\par\smallskip\noindent
\textit{Case 2: $d_n\to d\in\R$.}
In this case, $|j_n|=\eps_n^{-1}-d_n\to\infty$.
Passing to a subsequence, we may assume that
$j_n/|j_n|\to a$ for some $a\in S^1$.
Since $\eps_n^{-1}=|j_n|+d_n$, we have
\[
\begin{aligned}
y\in B_{\eps_n^{-1}}(-j_n)
&\iff |y+j_n|^2<(|j_n|+d_n)^2\\
&\iff \frac{j_n}{|j_n|}\cdot y
     +\frac{|y|^2}{2|j_n|}
     <d_n+\frac{d_n^2}{2|j_n|}.
\end{aligned}
\]
As $n\to\infty$, the two sides of the last inequality converge
locally uniformly to $a\cdot y$ and $d$, respectively.
Thus the outer disks converge locally to the half-plane
\[
\mathcal H=\{y\in\R^2:a\cdot y<d\}.
\]
 Hence
\[
 \begin{cases}
 (V\cdot\nabla)V+\nabla\Pi=0,\quad \Div V=0 &\text{in }\mathcal H,\\
 V=\eone &\text{on }\partial\mathcal H,\\
 \displaystyle\int_{\mathcal H}|\nabla V(y)|^2\dd y<8\pi .
 \end{cases}
\]
Step~3 of the proof of Theorem~\ref{thm:planegap} still applies: the perturbation vanishes outside the half-plane, so its stream function can be normalized to vanish there, and we use $\nabla^\perp(h_R\psi)$ without subtracting the annular mean. Since $\psi$ vanishes on a fixed fraction of every sufficiently large annulus, the same Poincar\'e bound holds and the test field has zero trace. Thus $V\equiv\eone$ in $\mathcal H$ and $w\equiv0$ in $\R^2$, again contradicting \eqref{eq:profilebounds}.
\end{proof}

\begin{lemma}\label{lem:ray}
Suppose that $E_\infty<8\pi$ and let $\mu$ be any limit in \eqref{eq:commonmeasure}. Then
\begin{equation}\label{eq:outerup}
 \mu(\{z:z_1<0\})=0 .
\end{equation}
Moreover, inside the open disk $\mu$ is supported on the downstream ray from the origin:
\begin{equation}\label{eq:ray}
 \supp\mu\cap B_1\subset\{(t,0):0\le t<1\}.
\end{equation}
\end{lemma}

\begin{proof}
Fix a subsequence defining $\mu$.
The main idea is to use a smooth approximation to
$\min\{z_1,0\}$ as a weight in the momentum equations.
Since this weight is nondecreasing and nonpositive
in the limit, the weighted identity will imply
\[
 \int_{\overline{B_1}}\min\{z_1,0\}\dd\mu(z)\ge0,
\]
which forces the upstream energy to vanish.
The main difficulty is the mixed term involving the
second derivative of the weight, which will be eliminated
by a parity property of the linearized limit.

\proofstep{1}{A weighted integral identity}
For $\eps>0$, take
\[
 h_\eps(t)=\frac{t-\sqrt{t^2+\eps^2}+\eps}{2}.
\]
Then $h_\eps(0)=0$, $h_\eps'\ge0$, $h_\eps''$ is even,
and $h_\eps(t)\to\min\{t,0\}$ uniformly as $\eps\to0$.
For fixed $\eps$, write $h=h_\eps(z_1)$ and set
\[
 A_n=\nabla^\perp(h\psi_n)=hq_n-h'\psi_n\etwo,
 \qquad G_n=\nabla^\perp(\eta_n h\psi_n).
\]
Testing \eqref{eq:NSscaled} with $A_n-G_n$ and
integrating by parts gives
\begin{align*}
 &\nu_n\int_{B_1}\nabla q_n:\nabla(hq_n-h'\psi_n\etwo)\dd z
 +\int_{B_1}h(U_n\cdot\nabla q_n)\cdot q_n\dd z
 -\int_{B_1}h'\psi_n(U_n\cdot\nabla q_{n,2})\dd z\\
 &=\nu_n\int_{B_1}\nabla q_n:\nabla G_n\dd z
 +\int_{B_1}(U_n\cdot\nabla q_n)\cdot G_n\dd z.
\end{align*}
Here we have used the fact that $U_n$ and $\nabla q_n$
vanish in the hole.

Since $h(0)=0$, we have $|h|\le C_h\delta_n$ on
$\supp\eta_n$. As in the proof of Lemma~\ref{lem:rate},
\[
 \|G_n\|_2+\nu_n\|\nabla G_n\|_2
 \le C_h\nu_n(\|\psi_n\|_\infty+\delta_n)=o(\nu_n).
\]
Hence, by \eqref{eq:qbounds}, the right-hand side
of the above identity is $o(\nu_n)$.

For the viscous term, using
$\nabla\psi_n=(-q_{n,2},q_{n,1})$ and
\eqref{eq:L2rate}, we obtain
\begin{align*}
 &\left|\int_{B_1}\nabla q_n:\nabla A_n\dd z
       -\int_{B_1}h|\nabla q_n|^2\dd z\right|\\
 &\qquad\le C_h\|\nabla q_n\|_2
       (\|q_n\|_2+\|\psi_n\|_2)=O_h(\sqrt{\nu_n}).
\end{align*}
Using $\Div U_n=0$, $U_n\cdot\nabla\psi_n=-q_{n,2}$
and $q_n=\psi_n=0$ on $S_1$, integration by parts gives
\begin{align*}
 \int_{B_1}h(U_n\cdot\nabla q_n)\cdot q_n\dd z
 &=-\frac12\int_{B_1}h'(1+q_{n,1})|q_n|^2\dd z,\\
 -\int_{B_1}h'\psi_n(U_n\cdot\nabla q_{n,2})\dd z
 &=\int_{B_1}q_{n,2}U_n\cdot\nabla(h'\psi_n)\dd z\\
 &=-\int_{B_1}h'q_{n,2}^2\dd z
   +\int_{B_1}h''(1+q_{n,1})\psi_nq_{n,2}\dd z.
\end{align*}
Put
\[
 \varphi_n=\frac{\psi_n}{\sqrt{\nu_n}},
 \qquad
 v_n=\frac{q_n}{\sqrt{\nu_n}}=\nabla^\perp\varphi_n.
\]
Combining the above estimates and dividing by $\nu_n$,
we obtain
\begin{align*}
 \int_{B_1}h|\nabla q_n|^2\dd z
 &=\int_{B_1}h'
       \left(\frac{|v_n|^2}{2}+v_{n,2}^2\right)\dd z
   +\frac1{2\nu_n}\int_{B_1}h'q_{n,1}|q_n|^2\dd z\\
 &\quad-\int_{B_1}h''q_{n,1}\varphi_nv_{n,2}\dd z
       -\int_{B_1}h''\varphi_nv_{n,2}\dd z+o(1).
\end{align*}
By Lemma~\ref{lem:critical},
\[
 \left|\frac1{2\nu_n}\int_{B_1}h'q_{n,1}|q_n|^2\dd z\right|
 \le C_h\nu_n^{-1}\int_{B_1}|q_n(z)|^3\dd z=o(1).
\]
By Lemma~\ref{lem:rate}, the Poincar\'e inequality
and \eqref{eq:diskconvergence},
\[
 \left|\int_{B_1}h''q_{n,1}\varphi_nv_{n,2}\dd z\right|
 \le C_h\|q_n\|_4\|\varphi_n\|_4\|v_n\|_2=o(1).
\]
Consequently,
\begin{align*}
 \int_{B_1}h|\nabla q_n|^2\dd z
 &=\int_{B_1}h'
       \left(\frac{|v_n|^2}{2}+v_{n,2}^2\right)\dd z\\
 &\quad-\int_{B_1}h''\varphi_nv_{n,2}\dd z+o(1).
\end{align*}
Since $h'\ge0$, it remains to show that the mixed term
on the right-hand side tends to zero.

\proofstep{2}{Parity of the linearized limit}
By Lemma~\ref{lem:rate} and the Poincar\'e inequality,
$\varphi_n$ is bounded in $H_0^1(B_1)$.
Passing to a further subsequence, we have
\[
 \varphi_n\weak\varphi\ \text{in }H_0^1(B_1),\qquad
 \varphi_n\to\varphi\ \text{in }L^2(B_1),\qquad
 v_n\weak v=\nabla^\perp\varphi\ \text{in }L^2(B_1).
\]
Since $h''$ is even, the mixed term will vanish if
\begin{equation}\label{eq:linearparity}
 \varphi(-z_1,z_2)=\varphi(z_1,z_2),\qquad
 v_2(-z_1,z_2)=-v_2(z_1,z_2).
\end{equation}
To prove \eqref{eq:linearparity}, fix
$f\in C_c^\infty(B_1)$ and set
\[
 A=\nabla^\perp f,\qquad
 G_n=\nabla^\perp\big[\eta_n(f-f(0))\big].
\]
Since $f-f(0)=O(\delta_n)$ on $\supp\eta_n$, we have
$\|G_n\|_2\le C_f\nu_n$ and
$\|\nabla G_n\|_2\le C_f$.
Testing \eqref{eq:NSscaled} with $A-G_n$ gives
\[
 \int_{B_1}(U_n\cdot\nabla q_n)\cdot A\dd z
 =-\nu_n\int_{B_1}\nabla q_n:\nabla(A-G_n)\dd z
 +\int_{B_1}(U_n\cdot\nabla q_n)\cdot G_n\dd z.
\]
By \eqref{eq:qbounds},
\[
 \left|\int_{B_1}(U_n\cdot\nabla q_n)\cdot A\dd z\right|
 \le C\big(\nu_n\|\nabla(A-G_n)\|_2+\|G_n\|_2\big)
 \le C_f\nu_n.
\]
On the other hand, integration by parts gives
\[
 \int_{B_1}(U_n\cdot\nabla q_n)\cdot A\dd z
 =-\int_{B_1}q_n\cdot\partial_1 A\dd z
 -\int_{B_1}(q_n\otimes q_n):\nabla A\dd z.
\]
Since the quadratic contribution is bounded by
$C_f\|q_n\|_2^2\le C_f\nu_n$, dividing by
$\sqrt{\nu_n}$ and passing to the limit yields
\[
 0=\int_{B_1}v\cdot\partial_1 A\dd z
 =\int_{B_1}\nabla\varphi\cdot\nabla\partial_1f\dd z
 =\ip{\partial_1\Delta\varphi}{f}.
\]
Hence $\partial_1\Delta\varphi=0$ in $\mathcal D'(B_1)$.
Since every horizontal section of the disk is an interval,
$\Delta\varphi$ depends only on $z_2$ in the
distributional sense and is therefore even in $z_1$.
Thus
\[
 \Delta\big[\varphi(-z_1,z_2)-\varphi(z_1,z_2)\big]=0
 \qquad\text{in }B_1.
\]
Since $\varphi\in H_0^1(B_1)$, uniqueness for the
Dirichlet problem implies that $\varphi$ is even in $z_1$.
Consequently, $v_2=-\partial_1\varphi$ is odd in $z_1$,
proving \eqref{eq:linearparity}.

By the strong convergence of $\varphi_n$, the weak
convergence of $v_{n,2}$ and \eqref{eq:linearparity},
\[
 \lim_{n\to\infty}
 \int_{B_1}h''(z_1)\varphi_n(z)v_{n,2}(z)\dd z
 =\int_{B_1}h''(z_1)\varphi(z)v_2(z)\dd z=0.
\]

\proofstep{3}{Vanishing of the upstream energy}
Combining Steps~1 and~2 and passing to the weak-star
limit gives
\begin{equation}\label{eq:weightedmeasureidentity}
 \int_{\overline{B_1}}h_\eps(z_1)\dd\mu(z)
 =\lim_{n\to\infty}\int_{B_1}h_\eps'(z_1)
 \left(\frac{|v_n(z)|^2}{2}+v_{n,2}^2(z)\right)\dd z.
\end{equation}
Here $h_\eps(z_1)$ is extended continuously beyond
$\overline{B_1}$ with compact support.
Since $h_\eps'\ge0$, letting $\eps\to0$ yields
\[
 0\le\int_{\overline{B_1}}\min\{z_1,0\}\dd\mu(z)\le0.
\]
As $\mu$ is nonnegative and $\min\{z_1,0\}$ is strictly
negative for $z_1<0$, this proves \eqref{eq:outerup}.

\proofstep{4}{Localization on the downstream ray}
For any nonnegative
$\phi\in C_c^\infty(B_1\setminus\{0\})$ and all large
$n$, $\supp\phi$ avoids the obstacle.
Testing the vorticity equation with $2\phi\omega_n$
and integrating by parts gives
\begin{align*}
 \int_{\mathcal G_n}\omega_n^2(z)U_n(z)\cdot\nabla\phi(z)\dd z
 &=2\nu_n\int_{\mathcal G_n}\phi(z)|\nabla\omega_n(z)|^2\dd z
 -\nu_n\int_{\mathcal G_n}\omega_n^2(z)\Delta\phi(z)\dd z\\
 &\ge-C_\phi\nu_n.
\end{align*}
Using \eqref{eq:commonbound} and letting $n\to\infty$
yields
\begin{equation}\label{eq:transportmeasure}
 \int_{B_1}\partial_1\phi(z)\dd\mu(z)\ge0,\qquad
 \partial_1\mu\le0
 \quad\text{in }\mathcal D'(B_1\setminus\{0\}).
\end{equation}

Fix $z^*\in B_1$ with $z_1^*\ge0$ and $z_2^*\ne0$.
Choose a nonnegative $\phi$ supported sufficiently close
to $z^*$, with $\phi(z^*)>0$.
Choose $t_0>0$ so that $\phi_t(z)=\phi(z+t\eone)$
has support, for every $0\le t\le t_0$, compactly
contained in $B_1\setminus\{0\}$, with
$\supp\phi_{t_0}\subset\{z_1<0\}$.
By \eqref{eq:transportmeasure},
\[
 \frac{\dd}{\dd t}\int_{B_1}\phi_t(z)\dd\mu(z)
 =\int_{B_1}\partial_1\phi_t(z)\dd\mu(z)\ge0.
\]
By \eqref{eq:outerup}, the integral vanishes at $t=t_0$
and hence also at $t=0$. Thus $z^*\notin\supp\mu$.
Together with \eqref{eq:outerup}, this proves
\eqref{eq:ray}.
\end{proof}

\subsection{Stream-function coordinates and the heat equation across the origin}\label{sub:heat}
The transport inequality \eqref{eq:transportmeasure} holds only in the punctured disk. It does not exclude concentration emanating from the origin along the downstream ray.
To resolve the vorticity near this ray we regard $X=z_1$ as time and magnify the transverse direction by $\nu_n^{-1/2}$.
The factor $\nu_n^{-1}$ from two transverse derivatives cancels the viscosity, placing transverse diffusion on the same scale as longitudinal transport.

The direct choice $S=z_2/\sqrt{\nu_n}$ would introduce the drift $\nu_n^{-1/2}U_{n,2}\partial_S$,
which the rate in Theorem~\ref{thm:uniformdisk} does not control.
Instead, we use $S=\Psi_n/\sqrt{\nu_n}$. The stream function is constant along streamlines, so the transverse drift disappears.
We shall show that the weak limit $F$ of the rescaled vorticity solves $\partial_XF-\partial_{SS}F=0$.
Its energy identity
\[
 \frac{\dd}{\dd X}\int_{\R}|F(X,S)|^2\dd S
 =-2\int_{\R}|\partial_S F(X,S)|^2\dd S\le0
\]
recovers the monotonicity along the flow expressed by \eqref{eq:transportmeasure} and identifies the dissipation due to transverse diffusion.
The essential point is to prove the equation across $X=0$. Only then can we infer $F\equiv0$ from vanishing upstream.

\par\smallskip\noindent\textbf{Stream-function coordinates.} Write $U_n=\nabla^\perp\Psi_n$ with $\Psi_n(0)=0$. In terms of the perturbation $q_n$ and its stream function $\psi_n$, we have $\Psi_n(z)=z_2+\psi_n(z)-\psi_n(0)$.
Since the zero extension is divergence free, \eqref{eq:commonbound} implies that $\Psi_n$ is uniformly Lipschitz,
and $\nabla\Psi_n=(-U_{n,2},U_{n,1})\to\etwo$ in $L^2(B_1)$.
By the normalization and compactness,
\begin{equation}\label{eq:streamlim}
 \Psi_n(z)\to z_2\quad\text{locally uniformly in }B_1.
\end{equation}
Set $S=S_n(z)=\Psi_n(z)/\sqrt{\nu_n}$. In the fluid domain,
\begin{equation}\label{eq:streamrules}
 \nabla S_n=\nu_n^{-1/2}(-U_{n,2},U_{n,1}),\quad
 U_n\cdot\nabla S_n=0,\quad \Delta S_n=-\nu_n^{-1/2}\omega_n .
\end{equation}
Since $U_n\cdot\nabla S_n=0$, transport acts only in the $X$ direction. The coefficient of transverse diffusion is
$\nu_n|\nabla S_n|^2=|U_n|^2$, which tends to one on compact subsets away from the origin.
Set $J_0=(-1,1)$ and $\mathcal C=J_0\times\R$.
Fix a bounded open interval $J\Subset J_0$ and choose $h>0$ so that $Q=J\times(-2h,2h)\Subset B_1$.
Take $0\le\chi\le1$, $\chi\in C_c^\infty((-h,h))$, equal to one on $[-h/2,h/2]$.
For any $J'\Subset J\setminus\{0\}$, by \eqref{eq:commonbound},
$U_{n,1}\ge1/2$ eventually holds on $\overline{J'}\times[-2h,2h]$.
Thus for each $X\in J'$ the map $z_2\mapsto S_n(X,z_2)$ is strictly increasing on $(-2h,2h)$, with image
\[
 \mathcal I_n(X)=\big(S_n(X,-2h),S_n(X,2h)\big)
 =\left(\frac{\Psi_n(X,-2h)}{\sqrt{\nu_n}},\frac{\Psi_n(X,2h)}{\sqrt{\nu_n}}\right).
\]
Denote its inverse by $S\mapsto Y_n(X,S)$. Differentiating $\Psi_n(X,Y_n(X,S))=\sqrt{\nu_n}S$ gives
\begin{equation}\label{eq:jac}
 \partial_XY_n=\frac{\widetilde U_{n,2}}{\widetilde U_{n,1}},\quad
 \partial_SY_n=\frac{\sqrt{\nu_n}}{\widetilde U_{n,1}},\quad
 \dd z_1\dd z_2=\frac{\sqrt{\nu_n}}{\widetilde U_{n,1}}\dd X\dd S .
\end{equation}
Here $\widetilde f(X,S)=f(X,Y_n(X,S))$, and we denote the pullback by $g^\sharp(z)=g(z_1,S_n(z))$;
the latter requires no inverse. Set $w_n(z)=\chi(z_2)\omega_n(z)$ and define on $J'\times\R$
\[
 F_n(X,S)=
 \begin{cases}
 \nu_n^{1/4}w_n(X,Y_n(X,S)), & S\in\mathcal I_n(X),\\
 0, & S\notin\mathcal I_n(X).
 \end{cases}
\]
Since $\supp\chi\Subset(-h,h)$, we have $w_n$ equal to zero for $h\le |z_2|<2h$. Thus $F_n$ already vanishes inside the image interval near both endpoints.
Extension by zero in $S$ therefore produces no boundary terms in integration by parts. By \eqref{eq:jac},
\begin{equation}\label{eq:fnenergy}
 \int_{J'}\int_{\R}|F_n(X,S)|^2\dd S\dd X
 =\int_{J'}\int_{-2h}^{2h}\chi^2(z_2)U_{n,1}(z)\omega_n^2(z)\dd z_2\dd z_1\le C .
\end{equation}
The square of $\nu_n^{1/4}$ cancels the factor $\nu_n^{-1/2}$ in the change of variables. The bound is independent of $J',h$.

The inverse map is available only on local rectangles away from $X=0$, and the definition of $F_n$ depends on $h,\chi$.
We first show that the local weak limits agree on overlaps and inherit the vanishing of the upstream energy.

\begin{lemma}\label{lem:weakF}
Along a further subsequence of \eqref{eq:commonmeasure} there exists $F\in L^2(\mathcal C)$
such that for every admissible choice of $J',h,\chi$,
\begin{equation}\label{eq:fnweak}
 F_n\weak F\quad\text{in }L^2(J'\times\R).
\end{equation}
Moreover, $F=0$ almost everywhere in $\mathcal C\cap\{X<0\}$.
\end{lemma}

\begin{proof}
For $k\ge3$ set
\[
 J_k=\left(-1+\frac1{2k},1-\frac1{2k}\right),\qquad
 \mathcal J_k=\left\{X:\frac1k<|X|<1-\frac1k\right\}.
\]
On $J_k$ choose $h_k,\chi_k$. By \eqref{eq:fnenergy} a diagonal subsequence of the corresponding $F_n$ converges weakly on each
$\mathcal J_k\times\R$ to $F^{(k)}$.

Fix $M>0$. By \eqref{eq:streamlim}, for all large $n$ and every $X\in J'$,
we have $[-M,M]\subset\mathcal I_n(X)$ and, whenever $|S|\le M$,
\[
 |Y_n(X,S)|\le M\sqrt{\nu_n}+\|\Psi_n-z_2\|_{L^\infty(Q)}\longrightarrow0 .
\]
On the common interval of any two charts, both inverse images therefore eventually lie where both cutoffs equal one.
Strict monotonicity identifies the inverse images, so the corresponding $F_n$ agree on $|S|\le M$. Since $M$ is arbitrary,
$F^{(k+1)}=F^{(k)}$ almost everywhere on $\mathcal J_k\times\R$.
The uniform bound in \eqref{eq:fnenergy} and monotone convergence give a single $F\in L^2(\mathcal C)$.
Values on $X=0$ are immaterial. For any fixed $J',h,\chi$, choose $k$ so that $J'\subset \mathcal J_k$.
Compatibility and density in $L^2$ of functions compactly supported in the transverse variable give \eqref{eq:fnweak}.

If $\overline{J'}\subset\{X<0\}$, the closed rectangle $K_-=\overline{J'}\times[-2h,2h]$ misses the downstream ray.
By \eqref{eq:fnenergy}, \eqref{eq:commonmeasure} and \eqref{eq:ray},
\[
 \limsup_{n\to\infty}\int_{J'}\int_{\R}|F_n(X,S)|^2\dd S\dd X
 \le C\limsup_{n\to\infty}\int_{K_-}\omega_n^2(z)\dd z\le C\mu(K_-)=0 .
\]
This proves that $F$ vanishes upstream.
\end{proof}

\par\smallskip\noindent\textbf{Testing across the origin.} We first explain formally why $F$ should satisfy the heat equation.
On either side of $X=0$ take $\phi\in C_c^\infty(J'\times\R)$.
Since $U_n\cdot\nabla S_n=0$, transport differentiates only in $X$,
whereas $\nu_n|\nabla S_n|^2=|U_n|^2$ preserves transverse diffusion in the limit.
Testing the vorticity equation with $\chi\phi^\sharp$, integrating by parts and changing variables gives
\[
\begin{aligned}
 0&=\nu_n^{-1/4}\int_Q \omega_n(z)
 (U_n\cdot\nabla+\nu_n\Delta)(\chi\phi^\sharp)(z)\dd z\\
 &=\int_{J'}\int_{\R}F_n(X,S)
 \left(\phi_X+\frac{|\widetilde U_n|^2}{\widetilde U_{n,1}}\phi_{SS}\right)(X,S)
 \dd S\dd X+o(1).
\end{aligned}
\]
In view of $\widetilde U_n\to\eone$ and $F_n\weak F$, this formally yields
$\partial_XF-\partial_{SS}F=0$. Testing separately on the two sides, however, would leave open the possibility of
a source on $X=0$, preventing propagation of the zero upstream value.
We therefore work in the original coordinates with tests crossing the origin. We first estimate the velocity
in a thin stream tube near the origin.

\begin{lemma}\label{lem:narrow}
If $B_{2\rho}\Subset B_1$, then for every $M>0$ and all sufficiently large $n$,
\begin{equation}\label{eq:narrow}
 \int_{B_\rho\cap\{|S_n|\le M\}}|U_n(z)|^2\dd z\le CM\rho\sqrt{\nu_n}.
\end{equation}
where $C$ is independent of $M,\rho,n$.
\end{lemma}

\begin{proof}
Put $a_n=M\sqrt{\nu_n}$ and $T_{a_n}(t)=\max\{-a_n,\min\{t,a_n\}\}$. Choose a nonnegative cutoff
$\eta_\rho$ equal to one on $B_\rho$, supported in $B_{2\rho}$, with $|\nabla\eta_\rho|\le C/\rho$.
Throughout $B_1$ we have $-\Delta\Psi_n=\curl U_n=\omega_n$ in distributions.
Testing this identity with $\eta_\rho T_{a_n}(\Psi_n)$ gives
\begin{align*}
 &\int_{B_{2\rho}}\eta_\rho\mathbf1_{\{|\Psi_n|\le a_n\}}
                  |\nabla\Psi_n|^2\dd z\\
 &\quad=\int_{B_{2\rho}}\omega_n\eta_\rho T_{a_n}(\Psi_n)\dd z
 -\int_{B_{2\rho}}T_{a_n}(\Psi_n)\nabla\Psi_n\cdot\nabla\eta_\rho\dd z\\
 &\quad\le Ca_n\rho\|\omega_n\|_{L^2(B_{2\rho})}
     +\frac{Ca_n}{\rho}\int_{B_{2\rho}}|U_n(z)|\dd z
 \le Ca_n\rho .
\end{align*}
Since $|\nabla\Psi_n|=|U_n|$, we obtain
\eqref{eq:narrow}.
\end{proof}

Given $\phi\in C_c^\infty(\mathcal C)$, choose an interval $J\Subset J_0$ containing zero and $M\ge1$
such that $\supp\phi\subset J\times[-M,M]$. Choose $Q,h,\chi$ as at the beginning of this subsection. Put
\[
 \ip{\mathcal T_n}{\phi}
 =\nu_n^{-1/4}\int_Q\chi(z_2)U_{n,1}(z)\omega_n(z)\phi^\sharp(z)\dd z .
\]

\begin{lemma}\label{lem:pair}
Along the subsequence of Lemma~\ref{lem:weakF}, for every $\phi\in C_c^\infty(\mathcal C)$,
\begin{equation}\label{eq:pairlim}
 \ip{\mathcal T_n}{\phi}\longrightarrow
 \int_{\mathcal C}F(X,S)\phi(X,S)\dd X\dd S .
\end{equation}
\end{lemma}

\begin{proof}
Fix a sufficiently small $\rho>0$. On $|z_1|\ge\rho$ we change variables and use \eqref{eq:fnweak} to obtain
\[
 \lim_{n\to\infty}\nu_n^{-1/4}\int_{Q\cap\{|z_1|\ge\rho\}}
       \chi U_{n,1}\omega_n\phi^\sharp\dd z
 =\int_{\mathcal C\cap\{|X|\ge\rho\}}F(X,S)\phi(X,S)\dd X\dd S .
\]
On $|z_1|<\rho$, by \eqref{eq:streamlim}, for all large $n$ the condition $|S_n|\le M$ implies
\[
 |z_2|\le M\sqrt{\nu_n}+\|\Psi_n-z_2\|_{L^\infty(Q)}<2\rho .
\]
Hence by Lemma~\ref{lem:narrow},
\begin{align*}
 &\nu_n^{-1/4}\left|\int_{Q\cap\{|z_1|<\rho\}}\chi U_{n,1}\omega_n\phi^\sharp\dd z\right|\\
 &\qquad\le C_\phi\nu_n^{-1/4}\|\omega_n\|_{L^2(Q)}
 \left(\int_{B_{3\rho}\cap\{|S_n|\le M\}}|U_n(z)|^2\dd z\right)^{1/2}
 \le C_\phi\sqrt\rho .
\end{align*}
Since $F\in L^2(\mathcal C)$, the contribution of $|X|<\rho$ to the limiting integral is also $O_\phi(\sqrt\rho)$.
Letting $n\to\infty$ and then $\rho\downarrow0$ gives \eqref{eq:pairlim}.
\end{proof}

\begin{theorem}\label{thm:heat}
The function $F$ of Lemma~\ref{lem:weakF} satisfies the heat equation on the entire cylinder $\mathcal C$:
\begin{equation}\label{eq:wholeheat}
 \partial_X F-\partial_{SS}F=0\quad\text{in }\mathcal D'(\mathcal C).
\end{equation}
Consequently, $F=0$ almost everywhere in $\mathcal C$.
\end{theorem}

\begin{proof}
To exclude a source on $X=0$ in the limiting heat equation, we use the momentum equation in the original variables with tests crossing the origin.
Pulling back a test function from $(X,S)$ requires no inverse. We change variables only away from the origin and use Lemma~\ref{lem:narrow} near it.

\proofstep{1}{The test function and the five terms}
Fix $\phi\in C_c^\infty(\mathcal C)$. It suffices to prove that
\[
 \int_{\mathcal C}F(X,S)(\phi_X+\phi_{SS})(X,S)\dd X\dd S=0.
\]
Choose an open interval $J\Subset J_0$ containing zero and $M\ge1$ such that $\supp\phi\subset J\times[-M,M]$.
With the notation of Lemma~\ref{lem:pair}, take $Q=J\times(-2h,2h)$ and $\chi$ and write
\[
 Q_n=Q\cap\mathcal G_n,\qquad
 \Phi_n(z)=\chi(z_2)\phi(z_1,S_n(z)),\qquad
 \mathcal L_n^*=U_n\cdot\nabla+\nu_n\Delta.
\]
Extend $\Phi_n$ by zero outside $Q$. By the product rule,
\[
 \mathcal L_n^*\Phi_n
 =\chi\mathcal L_n^*\phi^\sharp
 +(U_{n,2}\chi'+\nu_n\chi'')\phi^\sharp
 +2\nu_n\chi'\partial_2\phi^\sharp.
\]
On the supports of $\chi'$ and $\chi''$ we have $|z_2|\ge h/2$. By \eqref{eq:streamlim}, for all sufficiently large $n$,
\[
 |S_n(z)|\ge\frac{|z_2|-\|\Psi_n-z_2\|_{L^\infty(Q)}}{\sqrt{\nu_n}}
 \ge\frac{h}{4\sqrt{\nu_n}}>M.
\]
Thus all terms involving $\chi'$ or $\chi''$ vanish. Using $U_n\cdot\nabla S_n=0$ and the chain rule gives
\begin{align*}
 U_n\cdot\nabla\phi^\sharp&=U_{n,1}(\phi_X)^\sharp,\\
 \Delta\phi^\sharp&=(\phi_{XX})^\sharp+2\partial_1S_n(\phi_{XS})^\sharp
 +|\nabla S_n|^2(\phi_{SS})^\sharp+\Delta S_n(\phi_S)^\sharp.
\end{align*}
Substituting \eqref{eq:streamrules} yields
\begin{equation}\label{eq:heatexpand}
 \begin{aligned}
 \mathcal L_n^*\Phi_n={}&\chi U_{n,1}(\phi_X)^\sharp
       +\chi|U_n|^2(\phi_{SS})^\sharp+\nu_n\chi(\phi_{XX})^\sharp\\
 &-2\sqrt{\nu_n}\chi U_{n,2}(\phi_{XS})^\sharp
       -\sqrt{\nu_n}\chi\omega_n(\phi_S)^\sharp .
 \end{aligned}
\end{equation}
To match the pairing in \eqref{eq:pairlim}, multiply \eqref{eq:heatexpand} by $\nu_n^{-1/4}\omega_n$ and integrate. Write
\[
 \mathcal A_n(\phi)=\nu_n^{-1/4}\int_{Q_n}\omega_n(z)\mathcal L_n^*\Phi_n(z)\dd z
 =\sum_{j=1}^5 I_{n,j},
\]
where
\begin{align*}
 I_{n,1}&=\nu_n^{-1/4}\int_{Q_n}\chi(z_2)U_{n,1}(z)\omega_n(z)(\phi_X)^\sharp(z)\dd z,\\
 I_{n,2}&=\nu_n^{-1/4}\int_{Q_n}\chi(z_2)|U_n(z)|^2\omega_n(z)(\phi_{SS})^\sharp(z)\dd z,\\
 I_{n,3}&=\nu_n^{3/4}\int_{Q_n}\chi(z_2)\omega_n(z)(\phi_{XX})^\sharp(z)\dd z,\\
 I_{n,4}&=-2\nu_n^{1/4}\int_{Q_n}\chi(z_2)U_{n,2}(z)\omega_n(z)(\phi_{XS})^\sharp(z)\dd z,\\
 I_{n,5}&=-\nu_n^{1/4}\int_{Q_n}\chi(z_2)\omega_n^2(z)(\phi_S)^\sharp(z)\dd z.
\end{align*}
We first show that $\mathcal A_n(\phi)\to0$. We then estimate the last three terms and identify the limits of the transport term $I_{n,1}$ and the transverse diffusion term $I_{n,2}$.

\proofstep{2}{Eliminating the inner boundary flux via the momentum equation}
We must correct $\Phi_n$, which need not be constant near the inner boundary. Choose $c_0>0$ such that $K_n\Subset B_{c_0\nu_n}$,
and take $0\le\theta\le1$, $\theta\in C_c^\infty(B_{2c_0})$, equal to one on $B_{c_0}$. Set
\[
 \theta_n(z)=\theta(z/\nu_n),\qquad
 f_n(z)=\Phi_n(z)-\theta_n(z)\big(\Phi_n(z)-\phi(0,0)\big).
\]
Then $f_n$ equals $\phi(0,0)$ near every inner boundary component and vanishes near the outer circle. Thus $\nabla^\perp f_n$ is a divergence-free field compactly supported in $\mathcal G_n$.
We use the identities
\[
 \Delta U_n=-\nabla^\perp\omega_n,\qquad
 (U_n\cdot\nabla)U_n=\nabla(|U_n|^2/2)+\omega_n(-U_{n,2},U_{n,1}),
\]
and test the momentum equations with $\nabla^\perp f_n$. In \eqref{eq:NSscaled} the pressure gradient and the gradient of the kinetic energy give zero after integration. Since
$(-U_{n,2},U_{n,1})\cdot\nabla^\perp f_n=-U_n\cdot\nabla f_n$, we obtain
\begin{equation}\label{eq:momenttest}
 \begin{aligned}
 0&=\nu_n\int_{\mathcal G_n}\nabla\omega_n(z)\cdot\nabla f_n(z)\dd z
 -\int_{\mathcal G_n}\omega_n(z)U_n(z)\cdot\nabla f_n(z)\dd z\\
 &=-\int_{\mathcal G_n}\omega_n(z)\mathcal L_n^*f_n(z)\dd z .
 \end{aligned}
\end{equation}
Integration by parts requires only compact support of $\nabla f_n$, with no information on the normal derivative of vorticity at the inner wall.

Write $B_n^*=B_{2c_0\nu_n}\cap\mathcal G_n$. By \eqref{eq:momenttest} and the product rule,
\[
 \mathcal A_n(\phi)=\nu_n^{-1/4}\int_{B_n^*}
 \omega_n(z)\mathcal L_n^*(\Phi_n-f_n)(z)\dd z=\sum_{j=1}^4 R_{n,j},
\]
where
\begin{align*}
 R_{n,1}&=\nu_n^{-1/4}\int_{B_n^*}\omega_n(z)\theta_n(z)\mathcal L_n^*\Phi_n(z)\dd z,\\
 R_{n,2}&=\nu_n^{-1/4}\int_{B_n^*}\omega_n(z)\big(\Phi_n(z)-\phi(0,0)\big)
 U_n(z)\cdot\nabla\theta_n(z)\dd z,\\
 R_{n,3}&=\nu_n^{3/4}\int_{B_n^*}\omega_n(z)\big(\Phi_n(z)-\phi(0,0)\big)
 \Delta\theta_n(z)\dd z,\\
 R_{n,4}&=2\nu_n^{3/4}\int_{B_n^*}\omega_n(z)\nabla\theta_n(z)\cdot\nabla\Phi_n(z)\dd z.
\end{align*}

On $B_n^*$, the normalization $\Psi_n(0)=0$ and \eqref{eq:commonbound} give
\[
 |\Psi_n(z)|\le C|z|\le C\nu_n,\qquad |S_n(z)|\le C\sqrt{\nu_n}.
\]
For large $n$, $\chi=1$ on $B_n^*$, so
\begin{align*}
 |\Phi_n(z)-\phi(0,0)|&\le C_\phi(|z_1|+|S_n(z)|)\le C_\phi\sqrt{\nu_n},\\
 |\nabla\Phi_n(z)|&\le C_\phi(1+\nu_n^{-1/2}|U_n(z)|)\le C_\phi\nu_n^{-1/2}.
\end{align*}
This gain explains the choice of the constant $\phi(0,0)$ in the correction. We also have
\[
 |\nabla\theta_n|\le C\nu_n^{-1},\qquad |\Delta\theta_n|\le C\nu_n^{-2},\qquad
 \int_{B_n^*}|\omega_n(z)|\dd z\le |B_n^*|^{1/2}\|\omega_n\|_{L^2(B_1)}\le C\nu_n .
\]

For $R_{n,1}$, \eqref{eq:heatexpand} and the uniform velocity bound give the pointwise estimate
\[
 |\theta_n\mathcal L_n^*\Phi_n|
 \le C_\phi\big(|U_n|+|U_n|^2+\nu_n+\sqrt{\nu_n}|U_n|+\sqrt{\nu_n}|\omega_n|\big)
 \le C_\phi(1+\sqrt{\nu_n}|\omega_n|).
\]
Hence
\begin{align*}
 |R_{n,1}|&\le C_\phi\nu_n^{-1/4}\int_{B_n^*}|\omega_n(z)|\dd z
  +C_\phi\nu_n^{1/4}\int_{B_n^*}\omega_n^2(z)\dd z\\
 &\le C_\phi(\nu_n^{3/4}+\nu_n^{1/4})\longrightarrow0 .
\end{align*}
For the other three terms we have, on $B_n^*$,
\begin{align*}
 |(\Phi_n-\phi(0,0))U_n\cdot\nabla\theta_n|
 &\le C_\phi\nu_n^{1/2}\nu_n^{-1}=C_\phi\nu_n^{-1/2},\\
 |(\Phi_n-\phi(0,0))\Delta\theta_n|
 &\le C_\phi\nu_n^{1/2}\nu_n^{-2}=C_\phi\nu_n^{-3/2},\\
 |\nabla\theta_n\cdot\nabla\Phi_n|
 &\le C_\phi\nu_n^{-1}\nu_n^{-1/2}=C_\phi\nu_n^{-3/2}.
\end{align*}
Substitution in the respective integrals gives
\begin{align*}
 |R_{n,2}|&\le C_\phi\nu_n^{-1/4}\nu_n^{-1/2}
 \int_{B_n^*}|\omega_n(z)|\dd z\le C_\phi\nu_n^{1/4}\longrightarrow0,\\
 |R_{n,3}|+|R_{n,4}|&\le C_\phi\nu_n^{3/4}\nu_n^{-3/2}
 \int_{B_n^*}|\omega_n(z)|\dd z\le C_\phi\nu_n^{1/4}\longrightarrow0.
\end{align*}
Combining these estimates yields
\begin{equation}\label{eq:holeerror}
 |\mathcal A_n(\phi)|\le\sum_{j=1}^4|R_{n,j}|\le C_\phi\nu_n^{1/4}\longrightarrow0 .
\end{equation}

\proofstep{3}{Longitudinal diffusion, the mixed derivative and the term containing $\Delta S_n$}
By \eqref{eq:commonbound} and smoothness of $\phi$,
\[
 |\chi(\phi_{XX})^\sharp|+|2\chi U_{n,2}(\phi_{XS})^\sharp|
 +|\chi(\phi_S)^\sharp|\le C_\phi .
\]
The first two terms contain one vorticity factor each, whereas $\nu_n\Delta S_n=-\sqrt{\nu_n}\omega_n$ introduces a second factor in the last term.
By \eqref{eq:commonbound},
\begin{align*}
 |I_{n,3}|&\le C_\phi\nu_n^{3/4}\int_{Q_n}|\omega_n(z)|\dd z
 \le C_\phi\nu_n^{3/4}|Q|^{1/2}\|\omega_n\|_{L^2(Q)}\longrightarrow0,\\
 |I_{n,4}|&\le C_\phi\nu_n^{1/4}\int_{Q_n}|\omega_n(z)|\dd z
 \le C_\phi\nu_n^{1/4}|Q|^{1/2}\|\omega_n\|_{L^2(Q)}\longrightarrow0,\\
 |I_{n,5}|&\le C_\phi\nu_n^{1/4}\int_{Q_n}\omega_n^2(z)\dd z
 \le C_\phi\nu_n^{1/4}\longrightarrow0.
\end{align*}
Together with \eqref{eq:holeerror} this gives $|I_{n,1}+I_{n,2}|\le C_\phi\nu_n^{1/4}$.

\proofstep{4}{Limits of transport and transverse diffusion}
Since $U_n$ vanishes in $K_n$, both principal terms can be integrated over $Q$. We use the tests $\phi_X$ and $\phi_{SS}$ with the same choice of $J,h,\chi$.
By Lemma~\ref{lem:pair},
\[
 I_{n,1}=\ip{\mathcal T_n}{\phi_X}\longrightarrow
 \int_{\mathcal C}F(X,S)\phi_X(X,S)\dd X\dd S .
\]

The transverse diffusion term has coefficient $|U_n|^2$, whereas \eqref{eq:pairlim} contains $U_{n,1}$.
Using $|U_n|^2-U_{n,1}=U_n\cdot(U_n-\eone)$, we write
\begin{align*}
 I_{n,2}&=\ip{\mathcal T_n}{\phi_{SS}}+J_n,\\
 J_n&=\nu_n^{-1/4}\int_Q\chi(z_2)\omega_n(z)
 U_n(z)\cdot(U_n(z)-\eone)(\phi_{SS})^\sharp(z)\dd z .
\end{align*}
By Lemma~\ref{lem:pair},
\[
 \ip{\mathcal T_n}{\phi_{SS}}\longrightarrow
 \int_{\mathcal C}F(X,S)\phi_{SS}(X,S)\dd X\dd S .
\]
It remains to prove that $J_n\to0$. Fix $\rho>0$ small enough that $B_{6\rho}\Subset B_1$. Set
\[
 Q_\rho^0=Q\cap\{|z_1|<\rho\},\qquad Q_\rho^1=Q\cap\{|z_1|\ge\rho\},\qquad
 D_{n,M}=Q\cap\{|S_n|\le M\}.
\]
Denote the contributions to $J_n$ from $Q_\rho^0$ and $Q_\rho^1$ by $J_{n,\rho}^{(0)}$ and $J_{n,\rho}^{(1)}$, respectively.
Since $\supp\phi\subset J\times[-M,M]$, we have
\[
 |\chi\omega_n U_n\cdot(U_n-\eone)(\phi_{SS})^\sharp|
 \le C_\phi\mathbf1_{D_{n,M}}|\omega_n||U_n||U_n-\eone|.
\]

On $Q_\rho^0\cap D_{n,M}$, by \eqref{eq:streamlim}, for large $n$,
\[
 |z_2|\le M\sqrt{\nu_n}+\|\Psi_n-z_2\|_{L^\infty(Q)}<2\rho,
\]
Hence $Q_\rho^0\cap D_{n,M}\subset B_{3\rho}\cap\{|S_n|\le M\}$. Here we use only $|U_n-\eone|\le C$.
By Cauchy--Schwarz and Lemma~\ref{lem:narrow},
\begin{align*}
 |J_{n,\rho}^{(0)}|
 &\le C_\phi\nu_n^{-1/4}\int_{Q_\rho^0\cap D_{n,M}}|\omega_n(z)||U_n(z)|\dd z\\
 &\le C_\phi\nu_n^{-1/4}\|\omega_n\|_{L^2(Q)}
 \left(\int_{B_{3\rho}\cap\{|S_n|\le M\}}|U_n(z)|^2\dd z\right)^{1/2}\\
 &\le C_\phi\nu_n^{-1/4}(\rho\sqrt{\nu_n})^{1/2}=C_\phi\sqrt\rho .
\end{align*}

On $Q_\rho^1$, by \eqref{eq:commonbound},
$\varepsilon_{n,\rho}=\|U_n-\eone\|_{L^\infty(Q_\rho^1)}\to0$ and eventually $U_{n,1}\ge1/2$.
We may therefore change variables along each vertical line using \eqref{eq:jac} to obtain
\begin{align*}
 \int_{Q_\rho^1\cap D_{n,M}}|U_n(z)|^2\dd z
 &=\sqrt{\nu_n}\int_{J\cap\{|X|\ge\rho\}}
 \int_{\mathcal I_n(X)\cap[-M,M]}
 \frac{|\widetilde U_n(X,S)|^2}{\widetilde U_{n,1}(X,S)}\dd S\dd X\\
 &\le C\sqrt{\nu_n}\int_J\int_{-M}^M\dd S\dd X
 \le C_{J,M}\sqrt{\nu_n}.
\end{align*}
It follows that
\begin{align*}
 |J_{n,\rho}^{(1)}|
 &\le C_\phi\nu_n^{-1/4}\varepsilon_{n,\rho}
 \int_{Q_\rho^1\cap D_{n,M}}|\omega_n(z)||U_n(z)|\dd z\\
 &\le C_\phi\nu_n^{-1/4}\varepsilon_{n,\rho}\|\omega_n\|_{L^2(Q)}
 \left(\int_{Q_\rho^1\cap D_{n,M}}|U_n(z)|^2\dd z\right)^{1/2}\\
 &\le C_\phi\varepsilon_{n,\rho}\longrightarrow0 .
\end{align*}
Thus $\limsup_{n\to\infty}|J_n|\le C_\phi\sqrt\rho$. Letting $\rho\downarrow0$ gives $J_n\to0$, and consequently
\[
 I_{n,2}\longrightarrow\int_{\mathcal C}F(X,S)\phi_{SS}(X,S)\dd X\dd S .
\]
Combining this with Step~3 yields
\[
 0=\lim_{n\to\infty}(I_{n,1}+I_{n,2})
 =\int_{\mathcal C}F(X,S)(\phi_X+\phi_{SS})(X,S)\dd X\dd S .
\]
This proves \eqref{eq:wholeheat}. We split the domain only to estimate the remainder after integration by parts;
no boundary terms arise on $z_1=\pm\rho$.

\proofstep{5}{Propagation of the upstream value: $F=0$}
Fix $a<0<b_0$ such that $[a,b_0]\Subset J_0$. To avoid differentiating the weak limit $F$ in an energy estimate, set
\[
 H(X,S)=\int_a^X F(t,S)\dd t,\qquad a<X<b_0.
\]
Since $F\in L^2(\mathcal C)$, we have $H\in H^1((a,b_0);L^2(\R))$ and $H_X=F$.
By \eqref{eq:wholeheat},
\[
 \partial_X(H_{SS}-F)=\partial_{SS}F-\partial_XF=0 .
\]
Thus $H_{SS}-F$ is independent of $X$. By Lemma~\ref{lem:weakF}, $H=F=0$ for $a<X<0$,
so throughout $(a,b_0)\times\R$ we have $H_{SS}=F=H_X$.
Since $H,H_{SS}\in L^2((a,b_0)\times\R)$, it follows that $H\in L^2((a,b_0);H^2(\R))$.
Testing this equation with $H$ and using $H(a,\cdot)=0$ gives, for $a<t<b_0$,
\begin{align*}
 0&=\int_a^t\int_\R H(X,S)(H_X-H_{SS})(X,S)\dd S\dd X\\
 &=\frac12\int_\R |H(t,S)|^2\dd S+
 \int_a^t\int_\R|\partial_SH(X,S)|^2\dd S\dd X .
\end{align*}
Hence $H=0$, so $F=H_X=0$. Since $a,b_0$ were arbitrary, the proof is complete.
\end{proof}

\subsection{From weak vorticity convergence to strong gradient convergence}\label{sub:compact}
To deduce vanishing of the enstrophy in the original coordinates from $F_n\weak0$, we must exclude two possibilities:
oscillation on bounded $S$ intervals and escape of energy to $|S|\to\infty$.
A compactness lemma deals with the former, a stream-function cutoff with the latter.

\begin{lemma}\label{lem:fluxcompact}
Let $J$ be an open interval and $\mathcal Q=J\times\R$.
Suppose that $F_n\weak F$ in $L^2(\mathcal Q)$,
\[
 \partial_X(F_n-\mathcal P_n)=\partial_S\mathcal B_n+\mathcal R_n
 \quad\text{in }\mathcal D'(\mathcal Q),
\]
and the following bounds hold in $L^2(\mathcal Q)$:
\[
 \|\partial_SF_n\|_2+\|\mathcal B_n\|_2+\|\mathcal R_n\|_2\le C,\qquad
 \|\mathcal P_n\|_2\to0,
\]
Then $F_n\to F$ in $L^2_{\loc}(\mathcal Q)$.
\end{lemma}
\begin{proof}
Fix a nondegenerate closed interval $I\Subset J$ and $M>0$. For $g\in C_c^\infty(\R)$, set
\[
 \ell_n(X)=\int_{\R}(F_n-\mathcal P_n)(X,S)g(S)\dd S,\qquad
 \ell(X)=\int_{\R}F(X,S)g(S)\dd S.
\]
Testing the equation with $\xi(X)g(S)$, where $\xi\in C_c^\infty(J)$, gives
\[
 \ell_n'(X)=-\int_{\R}\mathcal B_n(X,S)g'(S)\dd S
            +\int_{\R}\mathcal R_n(X,S)g(S)\dd S .
\]
By Cauchy--Schwarz, $\|\ell_n\|_{H^1(I)}\le C_g$. Since $\ell_n\weak\ell$ in $L^2(I)$,
compact embedding and uniqueness of the weak limit give $\ell_n\to\ell$ in $L^2(I)$.
Put $H_n=F_n-F$. Since $\mathcal P_n\to0$ in $L^2(\mathcal Q)$, we have
\[
 \lim_{n\to\infty}\int_I\left|\int_{\R}H_n(X,S)g(S)\dd S\right|^2\dd X=0 .
\]
The integral on the left before taking the limit is bounded by $C\|g\|_2^2$. By density the assertion extends to every $g\in L^2(\R)$.

Partition $[-M,M]$ into finitely many intervals of length at most $\delta$, denoted by $L_j$. Taking
$g=|L_j|^{-1}\mathbf1_{L_j}$ gives
$a_{n,j}(X)=|L_j|^{-1}\int_{L_j}H_n(X,S)\dd S\to0$ in $L^2(I)$.
By weak compactness, $\partial_S F\in L^2(\mathcal Q)$, so $\|\partial_S H_n\|_2\le C$.
On each $L_j$ subtract the mean, apply the one-dimensional Poincar\'e inequality and sum to obtain
\begin{align*}
 \int_I\int_{-M}^M |H_n(X,S)|^2\dd S\dd X
 &\le C\delta^2\int_I\int_{-M}^M|\partial_S H_n(X,S)|^2\dd S\dd X
   +\sum_j|L_j|\int_I|a_{n,j}(X)|^2\dd X .
\end{align*}
With the partition fixed, let $n\to\infty$. The upper limit is at most $C\delta^2$. Now let $\delta\downarrow0$.
\end{proof}

Fix a closed interval $I\Subset J_0\cap(0,\infty)$ and choose open intervals satisfying
$I\Subset J_+\Subset J_0\cap(0,\infty)$ and $J_-\Subset J_0\cap(-\infty,0)$.
Choose an open interval $J$ with $J_-\cup J_+\Subset J\Subset J_0$. With the notation of Section~\ref{sub:heat}, take $Q,h,\chi$ and write
$D_\pm=J_\pm\times(-2h,2h)$, $\mathcal C_+=J_+\times\R$.

By Theorem~\ref{thm:heat}, the weak limit of $F_n$ vanishes.
To exclude concentration in a fixed stream tube, we need
to strengthen the weak convergence to strong convergence.

Formally, since $U_n\to e_1$, the vorticity equation in
the rescaled stream-function coordinates takes the form
\[
 \partial_X F_n-\nu_n\partial_{XX}F_n
 -\partial_{SS}F_n\simeq0,
\]
which can be rewritten as
\[
 \partial_X(F_n-\nu_n\partial_X F_n)
 \simeq\partial_S(\partial_S F_n).
\]
The vorticity dissipation estimate suggests that
\[
 \|\partial_S F_n\|_2+
 \sqrt{\nu_n}\|\partial_X F_n\|_2\le C.
\]
In particular, $\nu_n\partial_X F_n\to0$ in $L^2$.
This motivates the application of
Lemma~\ref{lem:fluxcompact}.
The following lemma makes this argument rigorous by
retaining the exact diffusion fluxes in the new coordinates.

\begin{lemma}\label{lem:strongF}
For each fixed $M\ge1$,
\begin{equation}\label{eq:localstrongzero}
 \lim_{n\to\infty}
 \int_I\int_{-2M}^{2M}|F_n(X,S)|^2\dd S\dd X=0.
\end{equation}
\end{lemma}

\begin{proof}
By Lemma~\ref{lem:weakF} and Theorem~\ref{thm:heat},
$F_n\weak0$ in $L^2(\mathcal C_+)$.
To apply Lemma~\ref{lem:fluxcompact} we first use vorticity dissipation
to bound the transverse derivative $\partial_SF_n$. We then write the vorticity equation in divergence form
to isolate a vanishing flux in the longitudinal derivative.

By \eqref{eq:jac}, for any smooth function $u$,
the chain rule gives
\[
 \begin{aligned}
 \partial_X\widetilde u
 &=\widetilde{\partial_1u}
   +\widetilde{\partial_2u}\,\partial_XY_n
 =\widetilde{\partial_1u}
   +\frac{\widetilde U_{n,2}}{\widetilde U_{n,1}}
    \widetilde{\partial_2u},\\
 \partial_S\widetilde u
 &=\widetilde{\partial_2u}\,\partial_SY_n
 =\frac{\sqrt{\nu_n}}{\widetilde U_{n,1}}
   \widetilde{\partial_2u}.
 \end{aligned}
\]
In particular, since $F_n=\nu_n^{1/4}\widetilde w_n$,
\[
 \begin{aligned}
 \partial_SF_n
 &=\nu_n^{3/4}
   \frac{\widetilde{\partial_2w_n}}
        {\widetilde U_{n,1}},\\
 \partial_XF_n
 &=\nu_n^{1/4}
   \left(
   \widetilde{\partial_1w_n}
   +\frac{\widetilde U_{n,2}}{\widetilde U_{n,1}}
    \widetilde{\partial_2w_n}
   \right)
 =\nu_n^{1/4}
   \frac{\widetilde{U_n\cdot\nabla w_n}}
        {\widetilde U_{n,1}}.
 \end{aligned}
\]
These identities hold for $S\in\mathcal I_n(X)$.

By \eqref{eq:jac}, \eqref{eq:localdiss}
and $U_{n,1}\ge1/2$, we obtain
\begin{equation}\label{eq:transversalbound}
 \begin{aligned}
 \int_{\mathcal C_+}|\partial_SF_n|^2\dd X\dd S
 &=\nu_n\int_{D_+}
   \frac{|\partial_2w_n|^2}{U_{n,1}}\dd z\\
 &\le C\nu_n\int_{D_+}
   \big(\omega_n^2+|\nabla\omega_n|^2\big)\dd z
 \le C.
 \end{aligned}
\end{equation}

We next consider the longitudinal derivative. From $w_n(z)=\chi(z_2)\omega_n(z)$
and the vorticity equation we obtain on $D_+$
\[
 U_n\cdot\nabla w_n-\nu_n\Delta w_n=r_n,
\]
where
\[
 r_n=(U_{n,2}\chi'-\nu_n\chi'')\omega_n
      -2\nu_n\chi'\partial_2\omega_n.
\]
Consequently,
\[
 \partial_XF_n
 =\nu_n^{5/4}
   \frac{\widetilde{\Delta w_n}}{\widetilde U_{n,1}}
  +\nu_n^{1/4}
   \frac{\widetilde r_n}{\widetilde U_{n,1}}.
\]

To write diffusion in divergence form, set
\[
 G_n^*=\frac{\partial_1w_n}{U_{n,1}},
\]
and define the longitudinal and transverse fluxes by
\[
 \mathcal P_n=\nu_n^{5/4}\widetilde{G_n^*},
 \qquad
 \mathcal B_n=\nu_n^{3/4}
 \left(
 \widetilde{\partial_2w_n}
 -\widetilde U_{n,2}\widetilde{G_n^*}
 \right).
\]
The change-of-variable formulas above give
\[
 \begin{aligned}
 \partial_X\mathcal P_n
 &=\nu_n^{5/4}
 \left(
 \widetilde{\partial_1G_n^*}
 +\frac{\widetilde U_{n,2}}{\widetilde U_{n,1}}
  \widetilde{\partial_2G_n^*}
 \right),\\
 \partial_S\mathcal B_n
 &=\frac{\nu_n^{5/4}}{\widetilde U_{n,1}}
 \left(
 \widetilde{\partial_{22}w_n}
 -\widetilde{\partial_2U_{n,2}}\,\widetilde{G_n^*}
 -\widetilde U_{n,2}\widetilde{\partial_2G_n^*}
 \right).
 \end{aligned}
\]
Adding these identities and using
$U_{n,1}G_n^*=\partial_1w_n$ and $\Div U_n=0$,
we obtain
\[
 \begin{aligned}
 \partial_X\mathcal P_n+\partial_S\mathcal B_n
 &=\frac{\nu_n^{5/4}}{\widetilde U_{n,1}}
 \left(
 \widetilde U_{n,1}\widetilde{\partial_1G_n^*}
 +\widetilde{\partial_{22}w_n}
 -\widetilde{\partial_2U_{n,2}}\,\widetilde{G_n^*}
 \right)\\
 &=\frac{\nu_n^{5/4}}{\widetilde U_{n,1}}
 \left(
 \widetilde{\Delta w_n}
 -\widetilde{G_n^*}\,\widetilde{\Div U_n}
 \right)\\
 &=\nu_n^{5/4}
   \frac{\widetilde{\Delta w_n}}{\widetilde U_{n,1}}.
 \end{aligned}
\]
Hence
\begin{equation}\label{eq:localflux}
 \partial_X(F_n-\mathcal P_n)
 =\partial_S\mathcal B_n+\mathcal R_n,
 \qquad
 \mathcal R_n=\nu_n^{1/4}
 \frac{\widetilde r_n}{\widetilde U_{n,1}}.
\end{equation}
Since $\supp\chi\Subset(-h,h)$,
all terms vanish near both endpoints of $\mathcal I_n(X)$.
After extension by zero, \eqref{eq:localflux} therefore holds on the entire cylinder
$\mathcal C_+$.

It remains to bound the fluxes and the source term. By \eqref{eq:jac},
\eqref{eq:localdiss} and $U_{n,1}\ge1/2$, we have
\begin{align*}
 \int_{J_+}\int_{\R}
 |\mathcal P_n(X,S)|^2\dd S\dd X
 &=\nu_n^2\int_{D_+}
   \frac{|\partial_1w_n|^2}{U_{n,1}}\dd z\\
 &\le C\nu_n^2\int_{D_+}|\nabla\omega_n|^2\dd z
 \le C\nu_n,
\end{align*}
and
\begin{align*}
 &\int_{J_+}\int_{\R}
 |\mathcal B_n(X,S)|^2\dd S\dd X\\
 &\quad=\nu_n\int_{D_+}U_{n,1}
 \left|
 \partial_2w_n-\frac{U_{n,2}}{U_{n,1}}\partial_1w_n
 \right|^2\dd z\\
 &\quad\le C\nu_n\int_{D_+}
 \big(\omega_n^2+|\nabla\omega_n|^2\big)\dd z
 \le C.
\end{align*}
Since $U_{n,2}\to0$ uniformly on $\overline{D_+}$, we also obtain
\begin{align*}
 \int_{J_+}\int_{\R}
 |\mathcal R_n(X,S)|^2\dd S\dd X&=\int_{D_+}\frac{|r_n|^2}{U_{n,1}}\dd z\\
 &\quad\le
 C\big(\|U_{n,2}\|_{L^\infty(D_+)}^2+\nu_n^2\big)
 \int_{D_+}\omega_n^2\dd z
 +C\nu_n^2\int_{D_+}|\nabla\omega_n|^2\dd z\\
 &\quad\le
 C\big(\|U_{n,2}\|_{L^\infty(D_+)}^2+\nu_n\big)
 =o(1).
\end{align*}

Thus on $\mathcal C_+=J_+\times\R$,
\begin{equation}\label{eq:localfluxbounds}
 \|\mathcal P_n\|_{L^2(\mathcal C_+)}\longrightarrow0,
 \qquad
 \|\mathcal B_n\|_{L^2(\mathcal C_+)}
 +\|\mathcal R_n\|_{L^2(\mathcal C_+)}\le C.
\end{equation}
In view of \eqref{eq:transversalbound},
\eqref{eq:localflux} and \eqref{eq:localfluxbounds},
Lemma~\ref{lem:fluxcompact} yields
\[
 F_n\longrightarrow0
 \quad\text{in }L^2_{\loc}(\mathcal C_+),
\]
proving \eqref{eq:localstrongzero}.
\end{proof}

Lemma~\ref{lem:strongF} excludes concentration in every
fixed stream tube. However, since the transverse variable
$S$ ranges over $\R$, energy may still escape to infinity
in this variable.

To control the remaining energy, we introduce a cutoff
depending on the stream function,
\[
 Z_{n,M}(z)=
 \zeta\left(\frac{\Psi_n(z)}{M\sqrt{\nu_n}}\right),
\]
where $\zeta=0$ on $[-1,1]$ and $\zeta=1$ for $|s|\ge2$.
The key properties are
\[
 U_n\cdot\nabla Z_{n,M}=0,\qquad
 \nu_n|\nabla Z_{n,M}|^2\le\frac{C}{M^2}.
\]
Thus the cutoff produces no convective error, while
the diffusion error is of order $M^{-2}$.
Combined with the vanishing upstream enstrophy,
the weighted flux estimate \eqref{eq:streamflux}
then controls the vorticity outside the stream tube.

\begin{lemma}\label{lem:tail}
There is a constant $C$, independent of $M$, such that for every $M\ge1$,
\begin{equation}\label{eq:streamtail}
 \limsup_{n\to\infty}\int_I\int_{|S|\ge2M}|F_n(X,S)|^2\dd S\dd X
 \le \frac C{M^2}.
\end{equation}
\end{lemma}

\begin{proof}
By the change of variables \eqref{eq:jac} and the uniform
boundedness of $U_{n,1}$, we have
\[
\begin{aligned}
 &\int_I\int_{|S|\ge 2M}|F_n(X,S)|^2\dd S\dd X\\
 &\quad=\int_I\int_{\substack{|z_2|<2h\\|S_n(z)|\ge 2M}}
 \chi^2(z_2)U_{n,1}(z)\omega_n^2(z)\dd z_2\dd z_1\\
 &\quad\le C\int_I\int_{\substack{|z_2|<2h\\|S_n(z)|\ge 2M}}
 \chi^2(z_2)\omega_n^2(z)\dd z_2\dd z_1.
\end{aligned}
\]
It therefore suffices to estimate the enstrophy outside the
stream tube in the original coordinates.

Choose a smooth function $0\le\zeta\le1$ such that
$\zeta(s)=0$ for $|s|\le1$ and $\zeta(s)=1$ for $|s|\ge2$.
Set
\[
 Z_{n,M}(z)=\zeta\left(\frac{S_n(z)}{M}\right)
 =\zeta\left(\frac{\Psi_n(z)}{M\sqrt{\nu_n}}\right).
\]
By \eqref{eq:streamrules},
\[
 U_n\cdot\nabla Z_{n,M}=0,\qquad
 \nu_n|\nabla Z_{n,M}|^2
 =\frac1{M^2}
 \left|\zeta'\left(\frac{S_n}{M}\right)\right|^2
 |U_n|^2
 \le\frac C{M^2}.
\]
Moreover, since $\Psi_n(0)=0$ and
$\|\nabla\Psi_n\|_\infty\le C$, we have
\[
 |S_n(z)|\le\frac{C|z|}{\sqrt{\nu_n}}
 \le C\sqrt{\nu_n}
 \quad\text{in }B_{2c_0\nu_n},
\]
where $c_0>0$ is chosen so that
$K_n\Subset B_{c_0\nu_n}$.
Thus $Z_{n,M}$ vanishes near all inner boundary components.

Choose $0\le\eta\le1$, $\eta\in C_c^\infty(J)$,
increasing from zero to one in $J_-$, remaining equal to one
up to the right endpoint of $I$, and then decreasing to zero
in $J_+$. Set
\[
 Q_n=Q\cap\mathcal G_n,\qquad
 \alpha(z)=\eta(z_1)\chi(z_2),\qquad
 \theta_n(z)=\alpha(z)Z_{n,M}(z).
\]
Then $\theta_n$ is compactly supported in $Q_n$.
For large $n$, $U_{n,1}\ge1/2$ on $D_+$ by \eqref{eq:commonbound}.
Since $\eta=1$ on $I$, $0\le Z_{n,M}\le1$, and $\nu_n|\nabla Z_{n,M}|^2\le C/M^2$,
\eqref{eq:streamflux} with $a=0$, $q=\eone$ gives
\begin{align*}
 &\int_I\int_{-2h}^{2h}
 \chi^2(z_2)Z_{n,M}^2(z)\omega_n^2(z)\dd z_2\dd z_1\\
 &\quad\le C\int_{Q_n}
 \Big[\big(U_n(z)\cdot\nabla(\alpha^2)(z)\big)_+
       +\nu_n+M^{-2}\Big]\omega_n^2(z)\dd z.
\end{align*}
Here we used the uniform bound on $|\nabla\alpha|$.
Let $K_\chi=\overline J\times\supp\chi'$. By the choice of $\eta$,
$(\eta^2)'\le0$ on $J_+$; hence
\[
 \big(U_n\cdot\nabla(\alpha^2)\big)_+
 \le C\mathbf1_{D_-}+C|U_{n,2}|\mathbf1_{K_\chi}.
\]
Indeed, the longitudinal term has nonpositive sign on $D_+$,
while the transverse term is supported in $K_\chi$.
Consequently,
\begin{align*}
 &\int_I\int_{-2h}^{2h}
 \chi^2(z_2)Z_{n,M}^2(z)\omega_n^2(z)\dd z_2\dd z_1\\
 &\quad\le C\int_{D_-}\omega_n^2(z)\dd z
 +C\left(\|U_{n,2}\|_{L^\infty(K_\chi)}+\nu_n+M^{-2}\right)
 \int_{Q_n}\omega_n^2(z)\dd z\\
 &\quad\le o(1)+CM^{-2}.
\end{align*}
The upstream integral tends to zero by \eqref{eq:ray}, and
$\|U_{n,2}\|_{L^\infty(K_\chi)}\to0$ by \eqref{eq:commonbound}, since $K_\chi$ stays away from the origin.
Since $Z_{n,M}=1$ on $\{|S_n|\ge2M\}$, the preceding estimate and the change of variables at the beginning of the proof yield \eqref{eq:streamtail}.
\end{proof}

\par\smallskip
\pdfbookmark[3]{Proof of Theorem 4.4}{disk-strong-proof}
\begin{proof}[\normalfont\large\bfseries Proof of Theorem~\ref*{thm:strong}]
Fix a limiting measure $\mu$ as in \eqref{eq:commonmeasure} and pass to a further subsequence as in Lemma~\ref{lem:weakF}.
By Lemma~\ref{lem:ray}, it remains to exclude concentration on the downstream ray inside the disk, away from the origin.

Let $I\Subset(0,1)$ be a closed interval. For fixed $M\ge1$, split the integral in $S$ into the regions $|S|\le2M$ and $|S|>2M$.
The first contribution tends to zero by Lemma~\ref{lem:strongF}, while Lemma~\ref{lem:tail} bounds the second. Thus
\[
 \limsup_{n\to\infty}\int_I\int_{\R}|F_n(X,S)|^2\dd S\dd X
 \le \frac C{M^2}.
\]
Letting $M\to\infty$ and using \eqref{eq:fnenergy}, together with
$\chi=1$ on $[-h/2,h/2]$ and $U_{n,1}\ge1/2$ in $D_+$, we obtain
\begin{align*}
 \int_I\int_{-h/2}^{h/2}\omega_n^2(z_1,z_2)\dd z_2\dd z_1
 &\le2\int_I\int_{-2h}^{2h}\chi^2(z_2)U_{n,1}(z_1,z_2)\omega_n^2(z_1,z_2)\dd z_2\dd z_1\\
 &=2\int_I\int_{\R}|F_n(X,S)|^2\dd S\dd X\longrightarrow0.
\end{align*}
By \eqref{eq:commonmeasure} and lower semicontinuity on open sets,
\begin{align*}
 \mu(I^\circ\times\{0\})&\le\mu(I^\circ\times(-h/2,h/2))\\
 &\le\liminf_{n\to\infty}\int_I\int_{-h/2}^{h/2}\omega_n^2(z_1,z_2)\dd z_2\dd z_1=0 .
\end{align*}
Exhausting $(0,1)$ by such intervals and invoking \eqref{eq:ray}, we conclude that $\mu(B_1\setminus\{0\})=0$.
Hence, for every $0<r<R<1$, \eqref{eq:commonmeasure} gives
\[
 \limsup_{n\to\infty}\int_{A(r,R)}|\nabla U_n(z)|^2\dd z
 \le\mu(\overline{A(r,R)})=0 .
\]
Since the argument applies to every subsequence, \eqref{eq:strongdisk} holds for the full sequence.
\end{proof}

The constant velocity on the outer circle was used to identify the Euler limit and to prove that the upstream energy vanishes.
From Step~3 of the proof of Lemma~\ref{lem:ray} onward, all tests are supported in the interior of the disk. This gives the following local result.

\begin{corollary}\label{cor:localdisk}
Let $\nu_n>0$, $\nu_n\to0$, and $K_n\Subset B_{C_0\nu_n}$.
Suppose that $U_n$ satisfies \eqref{eq:NSscaled} in $\mathcal G_n=B_1\setminus K_n$, vanishes on $\partial K_n$, and satisfies \eqref{eq:commonbound} after extension by zero into $K_n$.
If
\[
 |\nabla U_n|^2\dd z\weakstar \mu\quad\text{in }B_1,\qquad
 \mu(B_1\cap\{z_1<0\})=0 ,
\]
then $\mu(B_1\setminus\{0\})=0$. No boundary condition on $S_1$ is required.
\end{corollary}
\begin{proof}
By \eqref{eq:commonbound}, $U_n\to\eone$ in $L^2_{\loc}(B_1)$.
Applying \eqref{eq:detidentity} to $U_n-\eone$ in $B_1$ yields $\omega_n^2\dd z\weakstar\mu$.
The local dissipation estimate \eqref{eq:localdiss} still follows from \eqref{eq:basicdiss}.
Since $\mu$ vanishes upstream, the translation argument in Step~3 of the proof of Lemma~\ref{lem:ray} gives \eqref{eq:ray}.
The correction in the proof of Theorem~\ref{thm:heat} requires only that $K_n\subset B_{C_0\nu_n}$, and the upstream integral in Lemma~\ref{lem:tail} tends to zero by hypothesis.
The local arguments of Sections~\ref{sub:heat}--\ref{sub:compact} therefore apply, and \eqref{eq:localstrongzero} and \eqref{eq:streamtail} give the conclusion as above.
\end{proof}

\section{Whole-plane limits and strong convergence at intermediate scales}\label{sec:middle}
Theorems~\ref{thm:uniformdisk} and \ref{thm:strong} give locally uniform convergence of the velocities and local strong $L^2$ convergence of their gradients, respectively.
In physical coordinates these conclusions apply on annuli $A(rR_n,RR_n)$ for fixed $0<r<R<1$.
To compare the far field of a Leray limit with the outer boundary velocity, we must also consider radii $h_n$ satisfying
\begin{equation}\label{eq:middlescale}
 h_n\longrightarrow\infty,\qquad h_n/R_n\longrightarrow0 .
\end{equation}
The annulus $A(h_n,2h_n)$ then shrinks to the origin in disk coordinates, beyond the reach of these theorems.
Rescaling instead by $h_n$ fixes the annulus at $A(1,2)$ but sends the outer circle to infinity.
The boundary condition no longer identifies the limit. We first give a condition ensuring that it is a constant vector $c$.
We then prove local strong convergence without having to identify $c$ in advance.

\subsection{Identification of the whole-plane Euler limit}
Let $h_n$ satisfy \eqref{eq:middlescale} and set
\[
 V_n(z)=W_n(h_nz),\qquad L_n=R_n/h_n,\qquad
 \mathcal D_\infty=\limsup_{n\to\infty}D_n=\lambda^2E_\infty .
\]
Now $L_n\to\infty$ and $V_n$ solves in $B_{L_n}\setminus(h_n^{-1}K)$ the Navier--Stokes equations with viscosity $h_n^{-1}$.

Extend $V_n$ by zero in $h_n^{-1}K$. By the zero inner trace and \eqref{eq:qbounds},
$V_n\in H^1(B_{L_n})$ and
\begin{equation}\label{eq:scaleenergy}
 \Div V_n=0,\qquad \|V_n\|_{L^\infty(B_{L_n})}\le C,\qquad
 \int_{B_{L_n}}|\nabla V_n(z)|^2\dd z
 =\int_{\Omega_n}|\nabla W_n(y)|^2\dd y=D_n.
\end{equation}
\begin{lemma}\label{lem:scales}
Suppose that $E_\infty<\infty$.
Every subsequence has a further subsequence such that $V_n\weak V$ in $H^1_{\loc}(\R^2)$ and $V_n\to V$ in $L^2_{\loc}(\R^2)$,
where $V$ is a bounded Euler flow satisfying
\begin{equation}\label{eq:EulerD}
 \int_{\R^2}|\nabla V(z)|^2\dd z\le\mathcal D_\infty .
\end{equation}
If, for some $0<d<\lambda/2$,
\begin{equation}\label{eq:conecriterion}
 |V(z)-b|\le d\quad (|z|\ge1),\qquad
 \mathcal D_\infty<8\pi(\lambda-d)^2,
\end{equation}
then $V\equiv c$ is constant and $|c-b|\le d$.
\end{lemma}

\begin{proof}
By \eqref{eq:scaleenergy}, compact embedding on each fixed disk and a diagonal argument give the asserted convergences.
Weak lower semicontinuity on arbitrarily large disks yields \eqref{eq:EulerD}.
Away from the origin, testing the rescaled equations with $\nabla^\perp\zeta$ and letting $n\to\infty$ gives
\[
 \int_{\R^2} (V\cdot\nabla V)\cdot\nabla^\perp\zeta\dd z=0
 \qquad\big(\zeta\in C_c^\infty(\R^2\setminus\{0\})\big).
\]
Since $(V\cdot\nabla)V\in L^2(\R^2)$, the left-hand side is continuous in $\zeta$ for the $H^1$ norm. A point has zero $H^1$ capacity in two dimensions,
so the identity holds for all $\zeta\in C_c^\infty(\R^2)$. Thus $(V\cdot\nabla)V$ is curl free,
and simple connectivity of the plane gives the pressure in the Euler equations.

Without a fixed outer boundary, we use \eqref{eq:conecriterion} to bound the velocity projections onto two orthogonal directions from below by a positive constant outside a disk.
Indeed, by Theorem~\ref{thm:planecontinuity}, $V$ is continuous and
\[
 V(z)\cdot\frac{\eone\pm\etwo}{\sqrt2}\ge\frac{\lambda}{\sqrt2}-d>0
 \qquad(|z|>1).
\]
Applying the cutoff argument of Step~1 of Theorem~\ref{thm:planegap} to $\Div(V|\curl V|^2)=0$ shows that
$\curl V$ has compact support. Thus $V$ is bounded and harmonic outside a sufficiently large disk. There exists a constant vector $c$ such that
$V(z)\to c$ as $|z|\to\infty$, with $|c-b|\le d$. By \eqref{eq:conecriterion},
\[
 \int_{\R^2}|\nabla V(z)|^2\dd z\le\mathcal D_\infty
 <8\pi(\lambda-d)^2\le8\pi|c|^2 .
\]
Theorem~\ref{thm:planegap} now gives $V\equiv c$.
\end{proof}

\subsection{A lower bound for the mass of a concentration point}
On the disk the zero trace of the perturbation gave the quantitative estimate of Lemma~\ref{lem:rate}.
Here $V_n-c$ has trace on $S_{L_n}$ equal to $b-c$, which is not known to vanish.
To upgrade local $L^2$ convergence to uniform convergence, we estimate the energy required for a pointwise deviation from the limit.
We blow up near an atom of the energy measure, exclude a positive-viscosity limit, and show that the resulting Euler flow still has far-field velocity $c$.
If this flow is nonconstant, Theorem~\ref{thm:planegap} gives the required lower bound.

\begin{lemma}\label{lem:atom}
Let $u_n$ solve the unforced steady Navier--Stokes equations in an open set $D\subset\R^2$ with viscosities
$\eps_n>0$ tending to zero. Suppose that
\[
 \sup_n\left(\|u_n\|_{L^\infty(D)}+\|\nabla u_n\|_{L^2(D)}\right)<\infty,\qquad
 u_n\to c\quad\text{in }L^2_{\loc}(D),
\]
where $c\ne0$ is a constant vector. If $|\nabla u_n|^2\dd z\weakstar\mu$, then for every $a\in D$,
\begin{equation}\label{eq:atomgap}
 \mu(\{a\})=0\qquad\text{or}\qquad\mu(\{a\})\ge8\pi|c|^2.
\end{equation}
In particular, if $\limsup_{n\to\infty}\int_D|\nabla u_n(z)|^2\dd z<8\pi|c|^2$,
then $u_n\to c$ uniformly on compact subsets of $D$.
\end{lemma}

\begin{proof}
Rotate coordinates so that $c=\beta\eone$, where $\beta=|c|$.
Fix $0<d<\beta/8$ and set $\omega_n=\curl u_n$.

\proofstep{1}{Selection of a blow-up center}
Suppose that $\mu(\{a\})=m>0$. We claim that, for every
$B_T(a)\Subset D$ and all sufficiently large $n$, there exists
$a_n\in B_T(a)$ such that
\[
 |u_n(a_n)-c|\ge 2d.
\]

Suppose otherwise. Then, for some $B_T(a)\Subset D$ and along
a subsequence,
\[
 |u_n-c|<2d \quad\text{in }B_T(a).
\]
In particular,
\[
 u_{n,1}\ge\beta-2d>\frac{\beta}{2}
 \quad\text{in }B_T(a).
\]

For $0<r<T/2$, apply \eqref{eq:ballflux} with $q=\eone$ and $I=(-r,r)$.
By the uniform velocity and energy bounds, whenever $\eps_n\le T$,
\[
 \int_{B_r(a)}\omega_n^2(z)\dd z
 \le C\frac{r+\eps_n}{T}\int_{B_T(a)}\omega_n^2(z)\dd z
 \le C\frac{r+\eps_n}{T}.
\]

On the other hand, applying \eqref{eq:detidentity} to $u_n-c$
and using $u_n\to c$ in $L^2_{\loc}(D)$, we obtain
\begin{equation}\label{eq:samemeasure}
 \omega_n^2\dd z\weakstar\mu .
\end{equation}
Consequently,
\[
 0<m\le\mu(B_r(a))
 \le\liminf_{n\to\infty}
 \int_{B_r(a)}\omega_n^2(z)\dd z
 \le C\frac rT.
\]
Letting $r\downarrow0$ yields a contradiction and proves the claim.

Conversely, suppose along a subsequence that $z_n\to z_*\in D$ and $|u_n(z_n)-c|\ge d$. For every fixed ball with
$\overline{B_{2r}(z_*)}\subset D$ we have $(u_n)_{B_r(z_n)}\to c$. By \eqref{eq:KRdisk},
\[
 d^2\le C_*^2\limsup_{n\to\infty}\int_{B_r(z_n)}|\nabla u_n(z)|^2\dd z
 \le C_*^2\mu(\overline{B_{2r}(z_*)}).
\]
Letting $r\downarrow0$ gives
\begin{equation}\label{eq:atomcost}
 \mu(\{z_*\})\ge d^2/C_*^2=:\gamma>0 .
\end{equation}

\proofstep{2}{Blow-up and the energy upper bound}
Since $\mu(D)<\infty$, there are only finitely many atoms of mass at least $\gamma$.
We can therefore choose $\overline{B_{2T}(a)}\subset D$ containing no such atom other than $a$.
In this closed disk choose $a_n$ with $|u_n(a_n)-c|\ge2d$. Among points where the deviation is at least $d$, choose $b_n$ farthest from $a_n$. Thus
\[
 |a_n-b_n|=\max\big\{|z-a_n|:z\in\overline{B_{2T}(a)},\ |u_n(z)-c|\ge d\big\},
 \qquad |u_n(b_n)-c|\ge d .
\]
By \eqref{eq:atomcost}, both $a_n,b_n$ tend to $a$. Set
\[
 s_n=\max\{|a_n-b_n|,\eps_n\},\qquad v_n(y)=u_n(a_n+s_ny),\qquad
 \tau_n=\eps_n/s_n .
\]
Then $s_n\to0$ and $0<\tau_n\le1$. For large $n$ we have $B_T(a_n)\subset B_{2T}(a)$, hence
\[
 |v_n(0)-c|\ge2d,\qquad |v_n(y)-c|\le d\quad(1<|y|<T/s_n).
\]
On every fixed disk, $v_n$ eventually solves the steady equations with viscosity $\tau_n$.
Extract a diagonal subsequence such that $\tau_n\to\tau$, $v_n\weak v$ in $H^1_{\loc}(\R^2)$, $v_n\to v$ in $L^2_{\loc}(\R^2)$
and $|\nabla v_n|^2\dd y\weakstar\widetilde\mu$. Testing with compactly supported divergence-free fields and passing to the limit shows that $v$ solves the steady equations on the plane
with viscosity $\tau$. For fixed $R>0$ and sufficiently small $\rho>0$, eventually
$B_{Rs_n}(a_n)\subset\overline{B_\rho(a)}$. Hence
\[
 \widetilde\mu(B_R)\le\liminf_{n\to\infty}\int_{B_R}|\nabla v_n(y)|^2\dd y
 =\liminf_{n\to\infty}\int_{B_{Rs_n}(a_n)}|\nabla u_n(z)|^2\dd z
 \le\mu(\overline{B_\rho(a)}).
\]
Letting $\rho\downarrow0$ and then $R\to\infty$ and using weak lower semicontinuity gives
\begin{equation}\label{eq:massinherit}
 \int_{\R^2}|\nabla v(y)|^2\dd y\le\widetilde\mu(\R^2)\le m .
\end{equation}

\proofstep{3}{Exclusion of a positive-viscosity limit}
If $\tau>0$, then $v/\tau$ is an entire $D$-solution with unit viscosity. By the Liouville theorem of Gilbarg and Weinberger
\cite[Theorem~2, p.~389]{GW}, $v$ is constant.
Since $\tau_n\ge\tau/2$ eventually, \eqref{eq:basicdiss} bounds $\nabla\curl v_n$ uniformly in $L^2_{\loc}(\R^2)$.
By $\Delta v_n=-\nabla^\perp\curl v_n$ and interior elliptic estimates, $v_n$ is bounded in $H^2_{\loc}(\R^2)$,
hence converges locally uniformly to $v$ along a subsequence. It follows that
\[
 |v(0)-c|\ge2d,\qquad |v(2\eone)-c|\le d ,
\]
contradicting constancy of $v$. Thus $\tau=0$, $v$ is an entire Euler flow, and eventually $s_n=|a_n-b_n|$.

\proofstep{4}{The far field of the Euler profile}
To relate the original constant $c$ to the far field of the blow-up, we estimate the vorticity in $A_{a_n}(s_n,T)$.
There $|u_n-c|\le d$, so for $q_\pm=(\eone\pm\etwo)/\sqrt2$ we have
$u_n\cdot q_\pm\ge\beta/\sqrt2-d\ge\beta/2$.
For $4s_n\le r\le T/4$, consider the four strips determined by
\[
 q\in\{q_+,q_-\},\qquad I\in\{[r/2,2r],[-2r,-r/2]\}.
\]
Since $r/2>s_n$, each intersection $\Sigma_{a_n,q}(I)\cap B_T(a_n)$ lies in $A_{a_n}(s_n,T)$,
where the required positivity holds. Applying \eqref{eq:ballflux} and using $\eps_n\le s_n$ gives
\[
 \int_{\Sigma_{a_n,q}(I)\cap B_{T/2}(a_n)}\omega_n^2(z)\dd z
 \le C\frac{r+\eps_n}{T}\int_{B_T(a_n)}\omega_n^2(z)\dd z
 \le C\frac rT.
\]
As $q_+$ and $q_-$ are orthogonal, the four strips cover $A_{a_n}(r,2r)$,
which is contained in $B_{T/2}(a_n)$.
Summing and applying Cauchy--Schwarz gives
\begin{equation}\label{eq:localdyad}
 \int_{A_{a_n}(r,2r)}\omega_n^2(z)\dd z\le C\frac rT,\qquad
 \int_{A_{a_n}(r,2r)}\frac{|\omega_n(z)|}{|z-a_n|}\dd z\le C\sqrt{\frac rT}.
\end{equation}
Fix $L\ge4$. By the first estimate in \eqref{eq:localdyad},
\[
 \int_{A(L,2L)}|\curl v_n(y)|^2\dd y
 =\int_{A_{a_n}(Ls_n,2Ls_n)}\omega_n^2(z)\dd z
 \le C\frac{Ls_n}{T}\longrightarrow0 .
\]
By weak lower semicontinuity and the arbitrariness of $L$, $v$ is curl free and divergence free for $|y|>4$, hence harmonic there. By boundedness and removability after inversion,
$v(y)$ tends as $|y|\to\infty$ to a constant vector $c_*$.

Fix $0<\delta<1/8$. For large $n$, $Ls_n<\delta T$. Set $r_{n,j}=2^jLs_n$. By the second estimate in \eqref{eq:localdyad},
\[
 \int_{A_{a_n}(Ls_n,\delta T)}\frac{|\omega_n(z)|}{|z-a_n|}\dd z
 \le C\sum_{\substack{j\ge0\\r_{n,j}<\delta T}}\sqrt{\frac{r_{n,j}}T}
 \le C\sqrt{\delta}.
\]
Apply \eqref{eq:radialtransfer} with center $a_n$ and radii $Ls_n$ and $\delta T$.
On the inner circle the velocity is $v_n(Le_r)$. Since $a_n\to a$, local strong $L^2$ convergence and the gradient bound give
$u_n(a_n+\,\cdot\,)\weak c$ in $H^1(A(\delta T/2,2\delta T))$.
By weak continuity of the traces on $S_L$ and $S_{\delta T}$, letting $n\to\infty$ gives
\begin{equation}\label{eq:zoommean}
 \left|2\pi c-\int_0^{2\pi}v(Le_r(\theta))\dd\theta\right|\le C\sqrt{\delta}.
\end{equation}
Letting $\delta\downarrow0$ and then $L\to\infty$ yields $c_*=c$.

\proofstep{5}{The mass bound from the whole-plane energy gap}
If $v\not\equiv c$, Theorem~\ref{thm:planegap} and \eqref{eq:massinherit} give
\[
 m\ge\int_{\R^2}|\nabla v(y)|^2\dd y\ge8\pi|c|^2 .
\]
If $v\equiv c$, put $y_n=(b_n-a_n)/s_n$. After extraction $y_n\to y_*$, with $|y_*|=1$, and
$|v_n(0)-c|\ge2d$, $|v_n(y_n)-c|\ge d$. On the fixed disk $B_3$ apply to $v_n$ the estimate \eqref{eq:atomcost},
obtaining $\widetilde\mu(\{0\})\ge\gamma$ and $\widetilde\mu(\{y_*\})\ge\gamma$. These points are distinct, so \eqref{eq:massinherit} gives
\[
 \gamma\le\widetilde\mu(\{0\})\le m-\gamma .
\]
Since $\tau_n\to0$ and $v_n\to c$ in $L^2_{\loc}(B_3)$, we can repeat the blow-up at the atom at the origin.
Each constant profile is again equal to $c$ by Step~4. Thus $d$ and $\gamma$ remain fixed, while the selected mass decreases by at least $\gamma$.
After finitely many steps we must obtain a nonconstant Euler flow with far field $c$ and energy at most $m$. Theorem~\ref{thm:planegap} gives \eqref{eq:atomgap}.

Finally, if the upper limit of the total energy is less than $8\pi|c|^2$, every subsequential limiting measure is atomless in $D$.
Failure of uniform convergence on a compact set would give a convergent sequence of points with deviation bounded away from zero. Decreasing $d$ if necessary,
we obtain a positive atom by \eqref{eq:atomcost}, a contradiction.
\end{proof}

\subsection{Local strong convergence at intermediate scales}
Although the perturbation need not vanish on the outer circle, in the plane we can translate compactly supported tests arbitrarily far upstream.
Finiteness of the limiting measure then gives the upstream bound required in Corollary~\ref{cor:localdisk}.

\begin{theorem}\label{thm:middle}
Suppose that $h_n$ satisfies \eqref{eq:middlescale} and that
\[
 V_n=W_n(h_n\,\cdot)\weak c\quad\text{in }H^1_{\loc}(\R^2),\qquad
 \mathcal D_\infty<8\pi|c|^2 ,
\]
where $c$ is a nonzero constant vector. Then for every $0<r<R<\infty$,
\begin{equation}\label{eq:strongmiddle}
 \lim_{n\to\infty}\sup_{r\le |z|\le R}|V_n(z)-c|=0,\qquad
 \lim_{n\to\infty}\int_{A(r,R)}|\nabla V_n(z)|^2\dd z=0 .
\end{equation}
\end{theorem}
\begin{proof}
\proofstep{1}{Local uniform convergence and normalization}
By compact embedding, $V_n\to c$ in $L^2_{\loc}(\R^2)$.
For every $D\Subset\R^2\setminus\{0\}$ and all sufficiently large $n$, $D$ misses the shrinking obstacles and
\[
 \limsup_{n\to\infty}\int_D|\nabla V_n(z)|^2\dd z
 \le\mathcal D_\infty<8\pi|c|^2 .
\]
Applying Lemma~\ref{lem:atom} to $V_n$ gives the first assertion of \eqref{eq:strongmiddle}.

Let $\beta=|c|$ and choose a rotation $O$ such that $O\eone=c/\beta$. Set
\[
 \widehat U_n(z)=\beta^{-1}O^{\mathsf T}V_n(Oz),\qquad
 \widehat p_n(z)=\beta^{-2}P_n(h_nOz),\qquad
 \widehat\nu_n=(\beta h_n)^{-1}.
\]
Then $\widehat U_n$ solves in $B_{L_n}\setminus\widehat K_n$, with viscosity $\widehat\nu_n$, the system
\eqref{eq:NSscaled}, where $\widehat K_n=h_n^{-1}O^{\mathsf T}K\Subset B_{C_0\widehat\nu_n}$.
After extension by zero in $\widehat K_n$,
\[
 \widehat U_n\to\eone\quad\text{locally uniformly in }\R^2\setminus\{0\},\qquad
 \|\widehat U_n\|_{L^\infty(B_{L_n})}+\|\nabla\widehat U_n\|_{L^2(B_{L_n})}\le C .
\]

\proofstep{2}{Vanishing upstream by finiteness of the measure}
Write $\widehat\omega_n=\curl\widehat U_n$. From any subsequence we can extract, by \eqref{eq:detidentity}, a further subsequence such that
\[
 |\nabla\widehat U_n|^2\dd z\weakstar\widehat\mu,\qquad
 \widehat\omega_n^2\dd z\weakstar\widehat\mu\quad\text{in }\R^2,\qquad
 \widehat\mu(\R^2)\le\beta^{-2}\mathcal D_\infty .
\]
Here we first pass to the limit on fixed disks and then exhaust the plane. For every nonnegative $\phi\in C_c^\infty(\R^2\setminus\{0\})$,
the argument of Step~3 of Lemma~\ref{lem:ray} leading to \eqref{eq:transportmeasure} gives
\[
 \int_{\R^2}\partial_1\phi(z)\dd\widehat\mu(z)\ge0 .
\]
Suppose now that $\supp\phi\subset\{z_1<0\}$. For $t\ge0$ the support of $\phi(\,\cdot+t\eone)$ moves to the left
and stays away from the origin. Thus
\[
 g(t)=\int_{\R^2}\phi(z+t\eone)\dd\widehat\mu(z),\qquad
 g'(t)=\int_{\R^2}\partial_1\phi(z+t\eone)\dd\widehat\mu(z)\ge0.
\]
On the other hand, $0\le g(t)\le\|\phi\|_\infty\widehat\mu(\{z_1<-t\})\to0,\quad \text{as}\  t\rightarrow +\infty$. Hence $g(0)=0$, that is,
\begin{equation}\label{eq:planeup}
 \widehat\mu(\{z_1<0\})=0 .
\end{equation}

\proofstep{3}{Application of the local result on a fixed disk}
Fix $M>R$. Since $L_n\to\infty$, eventually $B_M\subset B_{L_n}$.
On $B_1$ put $u_n(y)=\widehat U_n(My)$. The viscosity is now $\widehat\nu_n/M$
and the obstacle is $M^{-1}\widehat K_n\Subset B_{C_0\widehat\nu_n/M}$. For every $\xi\in C_c(B_1)$,
\begin{align*}
 \int_{B_1}\xi(y)|\nabla u_n(y)|^2\dd y
 &=\int_{B_M}\xi(z/M)|\nabla\widehat U_n(z)|^2\dd z\\
 &\longrightarrow\int_{B_M}\xi(z/M)\dd\widehat\mu(z).
\end{align*}
By \eqref{eq:planeup} the limiting measure vanishes on $B_1\cap\{y_1<0\}$.
Corollary~\ref{cor:localdisk} yields
\[
 \int_{A(r,R)}|\nabla V_n(z)|^2\dd z
 =\beta^2\int_{A(r/M,R/M)}|\nabla u_n(y)|^2\dd y\longrightarrow0 .
\]
Every subsequence admits such a further subsequence. Thus the second assertion in \eqref{eq:strongmiddle} holds for the full sequence.
\end{proof}

\section{Far-field matching for Leray limits}\label{sec:matching}
To prove Theorem~\ref{thm:main} we use Lemma~\ref{lem:radial} to compare velocities at the ends of a long annulus. The comparison reduces to a weighted vorticity estimate between the two ends.

Assume $E_\infty<8\pi$ and fix a Leray limit $W$. If \eqref{eq:farfield} fails, there are points $z_j\in\Omega$
such that $|z_j|\to\infty$ and $|W(z_j)-b|\ge 2d$. Decreasing $d>0$ if necessary, we may assume by $E_\infty<8\pi$ that
\begin{equation}\label{eq:dchoice}
 d<\lambda/2,\qquad \mathcal D_\infty<8\pi(\lambda-d)^2 .
\end{equation}
For each fixed $z_j$, interior regularity along the subsequence defining $W$ gives $W_n(z_j)\to W(z_j)$.
Choose successively $n_j$ so that $|z_j|<R_{n_j}/4$ and $|W_{n_j}(z_j)-b|>d$.
Relabel this subsequence, retaining $\mathcal D_\infty$ for the upper energy limit of the original sequence.

Put $T_n=R_n/4$. Moving inward from $S_{T_n}$, choose the first circle on which the maximum deviation from $b$ reaches $d$. More precisely, set
\[
 s_n=\max\{|z|:|z_n|\le|z|\le T_n,\ |W_n(z)-b|\ge d\}.
\]
By Theorem~\ref{thm:uniformdisk}, for each fixed $0<\delta<1$,
$\sup_{\delta T_n\le|z|\le T_n}|W_n(z)-b|\to0$. Hence $s_n\to\infty$ and $s_n/T_n\to0$.
By continuity and the choice of $s_n$,
\begin{equation}\label{eq:lastbad}
 \max_{|z|=s_n}|W_n(z)-b|=d,\qquad
 |W_n(z)-b|\le d\quad(s_n\le|z|\le T_n).
\end{equation}
We return to physical coordinates $z$ and write $\omega_n=\curl W_n$. Extend $W_n$ by zero in $K$,
so that $W_n$ is divergence free in $B_{R_n}$. Choose $\Psi_n$ with $W_n=\nabla^\perp\Psi_n$ and $\Psi_n(0)=0$.
By Lemma~\ref{lem:radial},
\begin{equation}\label{eq:compareends}
 \int_0^{2\pi}\!\big[W_n(T_ne_r)-W_n(s_ne_r)\big]\dd\theta
 =\int_{A(s_n,T_n)}\frac{\omega_n(z)}{|z|}e_\theta\dd z .
\end{equation}
We shall show that the left-hand side tends to a nonzero vector whereas the right-hand side tends to zero. We first identify the limits at the two ends.

\begin{lemma}\label{lem:ends}
Let $T_n=R_n/4$, $s_n\to\infty$ and $s_n/T_n\to0$, and assume \eqref{eq:dchoice} and \eqref{eq:lastbad}.
Along a subsequence there is a constant vector $c$ with $|c-b|=d$ such that
\begin{equation}\label{eq:uniformends}
 \begin{aligned}
 W_n(s_n\,\cdot)&\longrightarrow c &&\text{in }\R^2\setminus\{0\},\\
 W_n(T_n\,\cdot)&\longrightarrow b &&\text{in }B_4\setminus\{0\}.
 \end{aligned}
\end{equation}
Both convergences hold locally uniformly and strongly in $H^1_{\loc}$.
\end{lemma}

\begin{proof}
Since $s_n\to\infty$ and $s_n/R_n\to0$, we may apply Lemma~\ref{lem:scales} with $h_n=s_n$.
For each fixed $L>1$, eventually $Ls_n<T_n$. Hence by \eqref{eq:lastbad} and local strong $L^2$ convergence,
the Euler limit $V$ satisfies $|V-b|\le d$ on $1\le|z|\le L$, using Theorem~\ref{thm:planecontinuity}.
As $L$ is arbitrary, \eqref{eq:dchoice} and Lemma~\ref{lem:scales} give $V\equiv c$, with
$\mathcal D_\infty<8\pi(\lambda-d)^2\le8\pi|c|^2$.
Theorem~\ref{thm:middle} gives the first convergence in \eqref{eq:uniformends}. Passing to the limit on $S_1$ in \eqref{eq:lastbad} yields $|c-b|=d$.
At the outer end, since $W_n(T_nz)=\lambda U_n(z/4)$, Theorem~\ref{thm:uniformdisk} gives local uniform convergence of the velocity,
and Theorem~\ref{thm:strong} gives local strong $L^2$ convergence of the gradient. This proves the second assertion of \eqref{eq:uniformends}.
\end{proof}

Lemma~\ref{lem:ends} controls annuli of fixed aspect ratio at either end. Between them, \eqref{eq:lastbad} gives
$W_{n,1}\ge\lambda-d=:a_0>0$. This lower bound lets us control enstrophy by convective flux across vertical sections.
Applying the divergence theorem on an annulus also produces a flux through the inner circle. To remove it we use a stream-function weight vanishing near that circle.

\begin{lemma}\label{lem:weighted}
Let $s_n\to\infty$, $s_n/T_n\to0$ and $T_n\le R_n$. Assume $E_\infty<\infty$ and suppose that on
$A_n=A(s_n,T_n)$ we have $W_{n,1}\ge a_0>0$, where $a_0$ is independent of $n$.
Then for all sufficiently large $n$ and all $4s_n\le r\le T_n/4$,
\begin{equation}\label{eq:weightedvort}
 I_n(r):=\int_{A(r,2r)}\frac{|\omega_n(z)|}{|z|}\dd z
 \le C\left[\left(\frac{s_n}{r}\right)^{1/4}
               +\left(\frac r{T_n}\right)^{1/2}\right].
\end{equation}
Here $C$ is independent of $n,r$.
\end{lemma}

\begin{proof}
\proofstep{1}{Weighted enstrophy}
By \eqref{eq:qbounds} choose $M>0$ such that $\|W_n\|_{L^\infty(B_{R_n})}\le M$. Since $\Psi_n(0)=0$,
$|\Psi_n(z)|\le M|z|$. Put
\[
 k_n=2Ms_n,\qquad F_n(z)=\min\big\{(|\Psi_n(z)|-k_n)_+,\,\sqrt{T_n}\big\}.
\]
Then $F_n$ vanishes on $B_{2s_n}$. Since $W_n\cdot\nabla\Psi_n=0$, we have $W_n\cdot\nabla F_n=0$,
and $|\nabla F_n|\le M$ almost everywhere.
Choose $\eta\in C_c^\infty(B_1)$, $0\le\eta\le1$, equal to one on $B_{1/2}$.
Set $\eta_n(z)=\eta(z/T_n)$ and $\theta_n=\eta_n F_n$. Then $\theta_n$ is compactly supported in $A_n$.
Truncating $F_n$ at $\sqrt{T_n}$ controls the error from the outer cutoff. Indeed,
\[
 F_n^2|W_n\cdot\nabla(\eta_n^2)|\le C,\qquad
 F_n^2|\nabla\eta_n|^2\le C/T_n,\qquad
 \eta_n^2|\nabla F_n|^2\le C.
\]
Since $W_{n,1}\ge a_0$ and $\eta_n=1$ on $A(r,2r)$, applying \eqref{eq:streamflux} with
$a=0$, $q=\eone$, $I=(-2r,2r)$ and $Z=F_n$ gives
\begin{equation}\label{eq:streammoment}
 \begin{aligned}
 \int_{A(r,2r)}F_n^2(z)\omega_n^2(z)\dd z
 &\le C(r+1)\int_{A_n}\Big[F_n^2(z)|W_n(z)\cdot\nabla(\eta_n^2)(z)|\\
 &\qquad+F_n^2(z)|\nabla\eta_n(z)|^2+\eta_n^2(z)|\nabla F_n(z)|^2\Big]\omega_n^2(z)\dd z\\
 &\le Cr\int_{A_n}\omega_n^2(z)\dd z\le Cr .
 \end{aligned}
\end{equation}
Here we used $r\ge4s_n\to\infty$ and the uniform energy bound.

\proofstep{2}{From the weighted bound to $I_n(r)$}
By \eqref{eq:streammoment}, the bound $\int_{A_n}\omega_n^2(z)\dd z\le C$ and Cauchy--Schwarz,
\begin{equation}\label{eq:weightcs}
 \begin{aligned}
 I_n(r)^2
 &\le\frac1{r^2}\int_{A(r,2r)}(r+F_n^2(z))\omega_n^2(z)\dd z
          \int_{A(r,2r)}\frac{\dd z}{r+F_n^2(z)}\\
 &\le\frac Cr\int_{A(r,2r)}\frac{\dd z}{r+F_n^2(z)} .
 \end{aligned}
\end{equation}
By the definition of $F_n$,
\[
 \frac1{r+F_n^2(z)}\le\frac1{T_n}
      +\frac1{r+(|\Psi_n(z)|-k_n)_+^2}.
\]
Each vertical line intersects $A(r,2r)$ in at most two intervals. Since $\partial_2\Psi_n=W_{n,1}\ge a_0$,
on each interval we may set $t=\Psi_n(z_1,z_2)$, with $\dd z_2\le a_0^{-1}\dd t$. Thus
\begin{align*}
 \int_{A(r,2r)}\frac{\dd z}{r+F_n^2(z)}
 &\le\frac{3\pi r^2}{T_n}
 +\frac{2}{a_0}\int_{-2r}^{2r}\int_{\R}
     \frac{\dd t\,\dd z_1}{r+(|t|-k_n)_+^2}\\
 &=\frac{3\pi r^2}{T_n}+
 \frac{8r}{a_0}\left(\frac{2k_n}{r}+\frac{\pi}{\sqrt r}\right)
 \le C\left(\frac{r^2}{T_n}+s_n+\sqrt r\right).
\end{align*}
Substitution in \eqref{eq:weightcs} and taking square roots gives
\[
 I_n(r)\le C\left[\left(\frac{s_n}{r}\right)^{1/2}
                 +r^{-1/4}+\left(\frac r{T_n}\right)^{1/2}\right].
\]
For large $n$ we have $s_n\ge1$ and $s_n/r\le1/4$, so each of the first two terms is bounded by $(s_n/r)^{1/4}$.
This proves \eqref{eq:weightedvort}.
\end{proof}

\Needspace{6\baselineskip}\pdfbookmark[2]{Proof of Theorem 1.1}{main-proof}
\begin{proof}[\normalfont\large\bfseries Proof of Theorem~\ref*{thm:main}]
By \eqref{eq:uniformends} the left-hand side of \eqref{eq:compareends} converges to $2\pi(b-c)$,
of magnitude $2\pi d>0$. Since \eqref{eq:lastbad} guarantees $W_{n,1}\ge\lambda-d>0$,
we can apply Lemma~\ref{lem:weighted} on the intervening annuli. At the two ends we use Lemma~\ref{lem:ends} directly.

\proofstep{1}{The two end annuli}Fix an integer $m\ge2$. For large $n$, $2^ms_n<2^{-m}T_n$. Write
\[
 A_{n,m}^-=A(s_n,2^ms_n),\qquad A_{n,m}^+=A(2^{-m}T_n,T_n).
\]
Rescale by $z=s_ny$ and $z=T_ny$ at the two ends, respectively. By Lemma~\ref{lem:ends},
\begin{align*}
 \int_{A_{n,m}^-}|\nabla W_n(z)|^2\dd z
 &=\int_{A(1,2^m)}|\nabla_y[W_n(s_ny)]|^2\dd y\longrightarrow0,\\
 \int_{A_{n,m}^+}|\nabla W_n(z)|^2\dd z
 &=\int_{A(2^{-m},1)}|\nabla_y[W_n(T_ny)]|^2\dd y\longrightarrow0 .
\end{align*}
Since $|\omega_n|^2\le2|\nabla W_n|^2$, Cauchy--Schwarz gives
\[
 \int_{A_{n,m}^{\pm}}\frac{|\omega_n(z)|}{|z|}\dd z
 \le(4\pi m\log2)^{1/2}
 \left(\int_{A_{n,m}^{\pm}}|\nabla W_n(z)|^2\dd z\right)^{1/2}\longrightarrow0 .
\]

\proofstep{2}{Summation over the intervening annuli}Put $r_{n,j}=2^js_n$ and choose $N=N(n,m)$ so that $r_{n,N}<2^{-m}T_n\le r_{n,N+1}$.
For $m\le j\le N$ we have $4s_n\le r_{n,j}\le T_n/4$ and $r_{n,j}/T_n\le 2^{-m}2^{j-N}$.
By Lemma~\ref{lem:weighted},
\begin{align*}
 \int_{A(2^ms_n,2^{-m}T_n)}\frac{|\omega_n(z)|}{|z|}\dd z
 &\le\sum_{j=m}^N I_n(r_{n,j})\\
 &\le C\sum_{j=m}^N\left(2^{-j/4}+2^{-m/2}2^{(j-N)/2}\right)\\
 &\le C\left(2^{-m/4}+2^{-m/2}\right)\le C2^{-m/4}.
\end{align*}
Here $C$ is independent of $m,n$. Combining the three bounds, taking norms in \eqref{eq:compareends} and letting $m$ remain fixed as $n\to\infty$, we get
\[
 2\pi d\le\limsup_{n\to\infty}\int_{A(s_n,T_n)}
              \frac{|\omega_n(z)|}{|z|}\dd z\le C2^{-m/4}.
\]
Letting $m\to\infty$ gives a contradiction. Thus $W(z)\to b$ as $|z|\to\infty$.
\end{proof}

\section*{Acknowledgements}

During the preparation of this manuscript, the author used
ChatGPT 6 Astra to assist with literature searches, the review
of mathematical arguments, and language editing.
The author has checked and substantially revised all AI-generated
mathematical arguments and takes full responsibility for the
content of the final manuscript.

\end{document}